\documentclass[pdflatex,sn-basic,iicol]{sn-jnl}

\usepackage[T1]{fontenc}
\usepackage{graphicx}
\usepackage{multirow}
\usepackage{amsmath,amssymb,amsfonts}
\usepackage{xcolor}
\usepackage{booktabs}
\usepackage{makecell}
\usepackage{longtable}
\makeatletter
\def\LT@makecaption#1#2#3{%
  \LT@mcol\LT@cols c{\hbox to\z@{\hss\parbox[t]\LTcapwidth{%
    \tablecaptionfont\raggedright #1{#2\hskip2mm}#3\vphantom{y}\par
    \vskip\belowcaptionskip}%
  \hss}}}
\makeatother
\usepackage{pdflscape}
\usepackage{pifont}
\usepackage{calc}
\usepackage[section]{placeins}
\usepackage{pgfplots}
\usepgfplotslibrary{groupplots}
\pgfplotsset{compat=1.18}
\usepackage{tikz}
\usetikzlibrary{arrows.meta, positioning, calc, fit, backgrounds}

\hypersetup{colorlinks=true, allcolors=blue}

\makeatletter
\g@addto@macro\abstractfont{\unboldmath}
\makeatother

\newenvironment{resultstable}{\begin{table*}[!tp]}{\end{table*}}

\def\archfont{\small}\def\archgap{0.3cm}\def\archzshift{0.3cm}
\def\archAct{Activity\\Feature\\Calculation}\def\archInst{Instance\\Feature\\Calculation}
\def\archzlabel{$\mathbf{z}_i \in \mathbb{R}^{d_{out}}$\\$\forall i \in V$}
\def\archfitsep{6pt}\def\archfitextra{(xflab)}

\pgfplotsset{portfoliofig/.style={scale only axis, width=0.78\columnwidth, height=0.39\columnwidth, ymax=2.2,
  ylabel={Average $\phi$},
  legend columns=2, legend cell align=left,
  line width=0.4pt,%
  legend style={at={(0,1.03)}, anchor=south west, font=\footnotesize, inner xsep=2pt, draw=none,
    nodes={text width=0.28\columnwidth},
    /tikz/every even column/.append style={column sep=0pt}}}}

\newcommand{\tabneighborhead}{\makecell{Neighbor-\\specific\\attention}}
\newcommand{\tabmodelsep}{3pt}

\newcolumntype{H}{>{\raggedright\arraybackslash\hangindent=1em\hangafter=1}p{0.55\columnwidth}}

\newcommand{\tabablhead}{\textbf{Model} & \makecell{\textbf{Avg.}\\\textbf{$\phi$}} & \makecell{\textbf{Acc.}\\\textbf{(\%)}}
  & \makecell{\textbf{Gap closed}\\\textbf{(\%)}} & \makecell{\textbf{$\Delta$}\\\textbf{(pp)}}}
\newcommand{\tabablsep}{3pt}

\pgfplotsset{knnfig/.style={scale only axis, width=0.78\columnwidth, height=0.39\columnwidth,
    xtick={1,10,100,1000}, xticklabels={1,10,100,1000}, tick label style={font=\footnotesize},
    ymax=28,%
    legend columns=1,
    legend style={at={(0,1.03)}, anchor=south west, draw=none, font=\footnotesize}},
  subsetfig/.style={scale only axis, width=0.78\columnwidth, height=0.39\columnwidth,
    xlabel style={font=\small, align=center, text width=0.78\columnwidth},
    legend columns=1,
    legend style={at={(0,1.03)}, anchor=south west, draw=none, font=\footnotesize}}}

\newcolumntype{N}{@{}>{\raggedright\arraybackslash\hangindent=1em\hangafter=1}p{0.47\columnwidth}}
\newcolumntype{Q}{>{\raggedright\arraybackslash}p{0.31\columnwidth}@{}}
\newcommand{\prtabsep}{4pt}

\makeatletter
\def\iicol@brk{\\&\quad}
\def\iicol@brkNN{\nonumber\\&\quad}
\def\iicol@brkplain{\\&}
\newcommand{\iicolbreak}{\iicol@brk}
\newcommand{\iicolbreakNN}{\iicol@brkNN}
\newcommand{\iicolbreakplain}{\iicol@brkplain}
\makeatother

\newcommand{\cmark}{\ding{51}}
\newcommand{\xmark}{\ding{55}}

\theoremstyle{thmstyleone}
\newtheorem{proposition}{Proposition}

\begin{document}

\title[Algorithm Selection with GNNs for the RCPSP]{Algorithm Selection with Graph Neural Networks for the Resource-Constrained Project Scheduling Problem}

\author*[1]{\fnm{Hendrik} \sur{Weber}}\email{hendrik.weber@tum.de}

\author[1]{\fnm{Rainer} \sur{Kolisch}}\email{rainer.kolisch@tum.de}

\affil*[1]{\orgdiv{TUM School of Management}, \orgname{Technical University of Munich}, \orgaddress{\city{Munich}, \country{Germany}}}

\abstract{We address the Algorithm Selection Problem (ASP) for the Resource-Constrained Project Scheduling Problem (RCPSP). The objective is to learn a model capable of selecting, for each problem instance, the priority rule that minimizes the makespan. Our study investigates the effectiveness of graph neural networks (GNNs) that operate on the precedence graph representation in combination with precomputed instance features. We formulate the ASP as a classification task and additionally consider two cost-sensitive loss functions. We evaluate $36$ GNN configurations across three message-passing mechanisms and four portfolio sizes on instances from twelve benchmark sets. Our results demonstrate that instance-specific algorithm selection consistently outperforms the strategy of applying the single best rule across all instances: every GNN configuration achieves a significantly lower mean normalized makespan, closing between $15$ and $33\,\%$ of the gap to the virtual best solver, depending on the portfolio size. However, the studied design choices have only a negligible effect on performance, and the GNNs improve only slightly upon tabular baseline models. Our analysis suggests that the models primarily learn to recognize which benchmark set an instance originates from, rather than exploiting instance-specific structure.}

\keywords{Resource-Constrained Project Scheduling Problem, Machine Learning, Graph Neural Networks, Algorithm Selection Problem, Heuristics}

\maketitle

\section{Introduction}
\label{sec:introduction}

The Resource-Constrained Project Scheduling Problem (RCPSP) is one of the most extensively studied combinatorial optimization problems and continues to attract significant attention from both academics and practitioners. It involves scheduling a set of activities subject to precedence and resource constraints with the objective of minimizing the project makespan. Despite its seemingly simple formulation, the RCPSP has a wide range of practical applications, including manufacturing, construction, software engineering, and resource planning in the service industry. However, the RCPSP is known to be strongly NP-hard \citep{BLAZEWICZ198311}, and solving even small instances using exact methods can be computationally prohibitive. Consequently, a substantial portion of research efforts has focused on developing approximate solution methods that produce high-quality solutions within reasonable computation times.

Solution methods are typically evaluated against standardized instance sets to ensure robustness over a broad range of problem characteristics. However, it is also widely recognized that no single algorithm performs best across all instances \citep{smith2009cross}. Some algorithms may perform exceptionally well on specific subsets of instances, while performing poorly on others. This phenomenon, known as algorithm complementarity, provides a strong motivation for algorithm selection strategies. The Algorithm Selection Problem (ASP), originally formalized by \citet{rice1976algorithm}, asks: Given a space of problem instances and a set of algorithms, how can we choose the best algorithm for a given instance? Rice's framework is deliberately agnostic about how this selection is implemented. In practice, several studies have shown that supervised learning techniques can effectively address the ASP for the RCPSP and its variants \citep{MESSELIS2014511, GUO2021114116, Data_Driven_Meta_Learning_CHU2023106290}. To capture the structural differences between instances and learn the mapping from instances to algorithms, these studies rely on established RCPSP instance features such as the order strength or the resource-constrainedness. However, a potential shortcoming of these aggregate measures is that they compress complex, instance-specific information into low-dimensional representations. This representation is not necessarily injective, and different problem instances can end up with identical feature vectors, thereby obscuring meaningful differences between them.

Graph neural networks (GNNs) offer a way to address this limitation by learning directly over combinatorial structures. In the context of the RCPSP, each problem instance can naturally be modeled as an activity-on-node (AoN) network, where nodes represent activities and edges represent finish-to-start precedence constraints. The ASP can then be framed as a graph-level prediction task, in which a learned embedding of the precedence graph is used to select the algorithm that is expected to perform best on the given instance.

In this work, we propose a hybrid approach that combines explicit instance features with learned graph representations. Rather than discarding decades of research on instance characterization, we incorporate these handcrafted features as additional input channels to complement the graph embeddings learned by the GNN.

We limit the set of available algorithms that the model can choose from, i.e., the algorithm portfolio, to static priority rules applied with the serial variant of the schedule generation scheme (SGS) \citep{KOLISCH1996_Serial_Parallel_revisited}. These remain widely used in practice due to their interpretability, speed and ease of implementation, and many commercial project scheduling tools still rely on them. Machine learning-based algorithm selection thus offers vendors of scheduling software a way to improve solution quality without changing their existing scheduling logic.

We formulate the ASP as a classification task of selecting a single priority rule from the portfolio for each instance. We compare three loss functions: binary cross-entropy (BCE) \citep{Goodfellow-et-al-2016}, which treats all misclassifications equally, and two cost-sensitive alternatives, a listwise ranking loss \citep{learning_to_rank_cao2007} and an expected normalized makespan (ENM) loss \citep{smith2006minimum}, which account for the makespan difference to the best rule.

We combine these three loss functions with three message-passing mechanisms and evaluate the resulting models across four algorithm portfolio sizes. We compare their performance to the single best solver (SBS), i.e., the priority rule with the best average performance, applied to all instances, and to two established tabular models, a decision tree (DT) and a support vector machine (SVM).

Our central research question is whether a GNN-based selection model improves over these tabular models, i.e., whether the precedence graph contains information relevant to algorithm selection beyond what the instance features capture.

Our contributions are threefold. First, we propose a GNN-based selection model that combines learned representations of the precedence graph with precomputed instance features, and adapt two cost-sensitive loss functions to the algorithm selection setting. Second, we conduct a large computational study with 36 GNN model configurations on 10,984 instances from twelve benchmark sets. Third, through a stratified investigation of our results, we show that the model primarily learns to recognize which benchmark set an instance originates from, rather than exploiting instance-specific structure.

The remainder of the paper is structured as follows. Section~\ref{sec:problem_description} introduces the formal problem description and notation for both the RCPSP and the ASP. Section~\ref{sec:literature} reviews prior work on algorithm selection for the RCPSP and on GNNs for the RCPSP. Section~\ref{sec:methodology} presents the three loss functions and the general GNN framework of our selection model. Section~\ref{sec:dataset} describes the considered priority rules and instance sets, the selection of the algorithm portfolios, and the resulting potential for algorithm selection. Section~\ref{sec:computational_study} details the studied GNN architectures, the baseline models, and the experimental setup. Section~\ref{sec:results} reports the results, including a stratified analysis of the model predictions. Section~\ref{sec:ablation_study} examines the role of the input graph through an ablation study. Finally, Section~\ref{sec:conclusion} concludes the paper and outlines directions for future research.

\section{Problem Description \& Notation}
\label{sec:problem_description}

\subsection{Resource-Constrained Project Scheduling Problem}
\label{subsec:rcpsp}
We consider the standard RCPSP denoted as ${PS \mid \text{prec} \mid C_{\max}}$ in the three-field notation of \citet{BRUCKER19993_three_field_notation}. A project consists of a set $V = \{0, 1, \ldots, n, n+1\}$ of activities where activities $i=0$ and $i = n+1$ represent dummy (fictitious) start and finish activities, respectively. Activities compete for a shared set $K = \{1, \ldots, r\}$ of $r$ renewable resources, where $R_k$ denotes the constant per-period availability of resource type $k$. In each period, the total requirement of all activities in process must not exceed the availability $R_k$ of any resource $k \in K$. Each activity $i \in V$ is associated with a duration $p_i$ and a per-period requirement $r_{i,k}$ for each resource $k \in K$. The fictitious start and finish activities each have a duration and resource requirements of 0, i.e., $p_0 = p_{n+1} = 0$ and $r_{0,k} = r_{n+1,k} = 0 \; \forall k \in K$, and represent the project's start and finish events.
All problem parameters are assumed to be deterministic and non-negative integers.

Activities are related via a set $E$ of precedence constraints. Each tuple $(i,j) \in E$ indicates that activity $j$ cannot start unless the preceding activity $i$ has finished processing. The set of predecessors of activity $i$ is denoted as $\mathrm{Pred}(i) := \{j \mid (j,i) \in E\}$, the successors as $\mathrm{Succ}(i) := \{j \mid (i,j) \in E\}$. Using the AoN representation, we denote the directed acyclic graph that describes the precedence relations between activities as $G = (V, E)$.

The objective of the RCPSP is to determine a non-preemptive schedule, i.e., a start time $S_i$ for each activity $i \in V$, that minimizes the project's makespan~\eqref{eq:rcpsp_obj} subject to the precedence constraints~\eqref{eq:rcpsp_prec} and the resource constraints~\eqref{eq:rcpsp_res}. Since preemption is not allowed, it holds that $C_i = S_i + p_i \; \forall i \in V$, where $C_i$ denotes the completion time of activity $i$. The makespan of the project is then given by the completion time $C_{n+1}$ of the dummy finish activity, which we also denote as $C_{\max}$. A conceptual optimization model of the RCPSP can be given as follows, where $V_t$ denotes the set of all activities that are being processed at time point $t$:

\begin{align}
    \text{minimize}   \quad & C_{n+1} \label{eq:rcpsp_obj} \\
    \text{subject to} \quad & S_j - S_i \geq p_i
    && \forall (i,j) \in E \label{eq:rcpsp_prec} \\
    & \sum_{i \in V_t} r_{i,k} \leq R_k
    && \forall k \in K,\ \forall t \geq 0 \label{eq:rcpsp_res} \\
    & S_i \geq 0
    && \forall i \in V \label{eq:rcpsp_nonneg}
\end{align}

\subsection{Algorithm Selection Problem}
\label{subsec:asp}

In this work, we study the ASP for the RCPSP which arises when a decision maker has access to multiple solution algorithms but must limit their choice to a single one of them. To leverage the complementary strengths of the available algorithms, this selection is made on a per-instance basis. We adapt the original framework of \citet{rice1976algorithm} to the RCPSP as follows. Given a portfolio of candidate solution algorithms $A$ and the space of all problem instances $\mathcal{P}$, a selection mapping $S: \mathcal{P} \to A$ assigns to each instance $p \in \mathcal{P}$ the algorithm $S(p) \in A$ that is expected to perform best on it.

While Rice's framework allows for multiple performance criteria, our portfolio consists of 22 deterministic priority rules that each require only a single pass of the SGS. Additional performance criteria such as computation time \citep{Data_Driven_Meta_Learning_CHU2023106290} or robustness over multiple runs are therefore not relevant to our work. Instead, we measure performance solely by the makespan $C_{\max}(p,a)$ achieved when solving instance $p$ with algorithm $a$, normalized by the critical-path-based lower bound $cpm(p)$:
\begin{equation}
    \label{eq:performance}
    \phi_{p,a} := \frac{C_{\max}(p,a)}{cpm(p)}.
\end{equation}
This normalization preserves the relative ranking of algorithms on each instance, while making performance comparable across instances of different scales. Determining a high-quality selection mapping is the central challenge this research addresses and can be formalized as follows:
\begin{equation}
    \label{eq:generic_asp_formulation}
    S^* \in \arg\min_{S: \mathcal{P} \to A} \mathbb{E}_{p \in \mathcal{P}}\bigl[\phi_{p, S(p)}\bigr].
\end{equation}
Note that \citet{rice1976algorithm} originally employs a minimax criterion, i.e., evaluates a selection mapping by its worst-case performance across $\mathcal{P}$. We instead minimize the expected normalized makespan, which we believe better aligns with practical applications of algorithm selection for the RCPSP.

\section{Literature Review}
\label{sec:literature}
Learning-based techniques are increasingly integrated into solution approaches for combinatorial optimization problems and the corresponding body of literature has grown substantially in recent years. Thus, to limit the scope of our literature review, we organize it into two complementary parts: Section~\ref{subsec:asp_for_rcpsp} provides an overview of research regarding instance-based algorithm selection for the RCPSP and its variants. Section~\ref{subsec:gnn_for_rcpsp} adopts a methodological perspective and focuses on the application of graph-based learning approaches within resource-constrained project scheduling.%

\subsection{Algorithm Selection for Resource-Constrained Scheduling Problems}
\label{subsec:asp_for_rcpsp}

The concept of establishing a relationship between algorithm performance and instance characteristics for the RCPSP has a rich history and has been discussed as early as the 1970s. Early works compare the performance of priority rules across instances with differing characteristics and find that, e.g., the ratio of resource requirements to resource availability and the resource-constrainedness of an instance significantly affect which priority rule performs best \citep{davis_and_patterson_1975, Cooper_1976, GORDON1983163, AlvarezValdes1989}. \citet{Davis01061975} and \citet{patterson1976project} go one step further and develop multiple regression models that predict the solution quality of a given instance-algorithm pair. By subsequently selecting the priority rule with the lowest predicted objective function value, \citet{patterson1976project} presents the first instance-based algorithm selection framework for the RCPSP. These findings are later confirmed by Kolisch and co-authors, who demonstrate the importance of an instance's resource characteristics in several works: \citet{Kolisch1995ProGen} show that the resource strength has the highest impact on the computation times of an exact solution approach, while subsequent works use the resource strength and resource factor of an instance to decide between the serial and parallel SGS \citep{KOLISCH1996_Adaptive_search, KOLISCH1996_Serial_Parallel_revisited} and between different priority rules \citep{KOLISCH1996_Efficient_Prio_Rules}.

Some of the more recent research that addresses algorithm selection for the RCPSP and its variants includes the works of \citet{MESSELIS2014511}, \citet{Branch_and_Bound_GUO2023579}, \citet{GUO2021114116} as well as \citet{Data_Driven_Meta_Learning_CHU2023106290}, which our research builds upon. Given the strong relevance of their findings to our study, we discuss these works in greater detail, highlighting the concepts we extend and how our approach differs.

\citet{MESSELIS2014511} address the ASP for the Multi-Mode Resource-Constrained Project Scheduling Problem (MRCPSP), however limit their  algorithm portfolio to two metaheuristics. In order to quantify the potential benefits of an algorithm selection tool, the authors introduce the concepts of competitiveness ratio, equipotency, reach and potential impact. These measures are, however, limited to the context of the two considered algorithms. In Section~\ref{subsec:algorithm_portfolios}, we therefore adapt these concepts to larger algorithm portfolios. For the subsequent supervised learning task, the authors follow a classification and a regression approach.
\citet{MESSELIS2014511} find that all investigated classification models outperform the initially proposed regression-based approaches, thus we choose to focus our efforts on the former. As the authors only consider two metaheuristics and additionally exclude instances where both algorithms perform equally well, this results in a pure binary classification model. We, however, seek to extend our approach to algorithm portfolios of arbitrary size, therefore our proposed models will treat the ASP as a multi-label classification task instead.

\citet{GUO2021114116} address the ASP for the single-mode RCPSP and similarly to \citet{MESSELIS2014511} focus their work on DT-based approaches. However, instead of limiting their algorithm portfolio to two metaheuristics, the authors consider a set of 39 static and dynamic priority rules. While \citet{MESSELIS2014511} exclude instances where both algorithms perform equally well from their training data, \citet{GUO2021114116} approach the problem differently: They frame it as a multi-label classification task and apply the binary relevance method, training an independent binary classifier for each possible priority rule. The authors’ second proposed model approaches the learning task as a multi-class classification problem. By using a label powerset transformation, every unique combination of best-performing algorithms in the training data creates a distinct new label, meaning each observed combination is treated as a separate class within the model.
In their empirical findings, both models outperform the use of a single priority rule with respect to the average makespan of the test dataset. However, the authors also acknowledge that the superior performance of their multi-label model stems from its ability to predict (and execute) multiple priority rules during inference. In contrast, the multi-class model is restricted to executing only a single predicted priority rule and performs only marginally better than the single best priority rule.

In contrast to the previously discussed works, which focus on approximate solution approaches for the RCPSP, \citet{Branch_and_Bound_GUO2023579} introduce an algorithm selection approach for an exact solution procedure. Concretely, they consider 48 possible configurations of a branch-and-bound algorithm, that differ, e.g., in tree search strategy, branching order or lower bound calculation. Especially relevant to our research is the framing of this algorithm configuration problem as a label ranking problem instead of a classification problem as done in \citet{MESSELIS2014511} and \citet{GUO2021114116}: Based on the achieved makespans after a prespecified time limit, each training instance is labeled with a strict ordering of the algorithm configurations considered. The presented results suggest that the authors' proposed label ranking approach offers a promising avenue for further research. Whereas earlier classification approaches restrict the model to identifying only the best-performing algorithm, the label ranking approach preserves the full relative ordering of the algorithms considered. In Section~\ref{subsec:learning_task_loss_functions}, we argue that this approach can be further extended to capture not only the ordering but also the relative performance differences among algorithms.

Similar to \citet{MESSELIS2014511}, \citet{Data_Driven_Meta_Learning_CHU2023106290} address the ASP for the MRCPSP and treat it as a classification task, however their methodology differs in the following: They extend the algorithm portfolio to four metaheuristics, consequently facing the same challenges as \citet{GUO2021114116} with regard to how multiple positive labels should be approached. By introducing the continuously valued computation time as a secondary criterion regarding which algorithm performs best, the authors manage to effectively convert the problem into a multi-class classification problem, even when different metaheuristics achieve the same makespan for an instance. Because their chosen learning methods are SVMs, which are inherently binary classifiers, they employ a one-vs-rest (OvR) and a one-vs-one (OvO) strategy, resulting in multiple separate binary classification models. The authors achieve remarkable results with regard to the accuracies on the unseen test set, reporting an accuracy of 95\,\% for their OvR strategy. For this reason, we also include an OvR SVM approach in our computational study.

To the best of our knowledge, the most recent work on algorithm selection for the RCPSP is presented by \citet{ELSAYED2027107749}. Their approach, however, differs from the previously discussed works in the following: Instead of making an a priori selection of the algorithm to be run on a given instance, the authors embed their selection model within an evolutionary framework. Rather than learning from a set of previously solved instances, a new model is trained for each instance during the search, which decides in each generation whether to apply a genetic algorithm or a differential evolution algorithm. Consequently, instead of relying on static instance characteristics, their feature set comprises instance features that are normalized by the best makespan found so far, as well as the current state of the search, e.g., population diversity and stagnation.

Although these previous contributions in the field of algorithm selection for the RCPSP differ in what problem variant and solution approaches are considered or how the learning task is handled, they share a similar approach for generating an informative instance feature set for their respective learning models. They mostly rely on established RCPSP instance features that have been proposed over the past decades. Additionally, \citet{MESSELIS2014511} and \citet{Data_Driven_Meta_Learning_CHU2023106290} supplement these input features with statistical data of the instance's activities and resources, such as means of activity durations or the standard deviation of resource availabilities to name only a few. Since the number of activities and resource types may vary across problem instances, this approach enables the authors to capture some of the activity and resource characteristics without necessitating separate models for different instance sizes.

\subsection{Graph Neural Networks for the RCPSP}
\label{subsec:gnn_for_rcpsp}

This section addresses the application of GNNs in the context of the RCPSP. For two surveys summarizing the application of GNNs in the broader context of combinatorial optimization, we refer to \citet{peng2021graph} and \citet{cappart2023combinatorial}. Due to its close relationship to the RCPSP, we additionally refer to \citet{SMIT_2025} for a survey on the application of GNNs to the job shop scheduling problem.

\citet{teichteil_2023_fast} develop a heuristic based on imitating the solutions produced by a constraint programming solver. The authors represent an RCPSP problem instance via a heterogeneous graph that includes both activity and resource nodes with different edge types representing either precedence relations or resource requirements. Developing a GNN based on the transformer architecture, their proposed model makes a prediction of the start times of each activity node. As these predictions do not ensure the feasibility of the solution, the authors treat them as priority values of activities and subsequently generate a feasible solution with the serial SGS. The authors show that their proposed GNN-based heuristic consistently outperforms existing priority rules.

\citet{verhaeghe_et_al:LIPIcs.CP.2024.30} also propose a methodology that relies on solutions generated with a constraint programming solver, however their approach differs in the following: Instead of predicting node attributes (i.e., start times of activities), their work is focused on making edge-level predictions to infer additional precedence relationships, thus extending the partial ordering of activities defined by the precedence graph. The predicted precedence relationships are subsequently integrated into the constraint programming model as additional constraints or alternatively used to guide the search process of the constraint programming solver. For their prediction model, the authors employ a GraphSAGE-based GNN, using only activity durations and normalized resource requirements as node features.

\citet{teichteil_2023_fast} and \citet{verhaeghe_et_al:LIPIcs.CP.2024.30} demonstrate successful applications of GNNs for node-level predictions and edge-level predictions for the RCPSP, respectively. Methods that address graph-level representations for the RCPSP, as needed for the considered instance-based ASP, have primarily emerged from  the reinforcement learning literature. In the following, we discuss these works with an explicit focus on how the authors choose to capture the scheduling state of a problem instance  via GNNs.

\citet{Zhao_RCPSP_GNN_RL} treat the sequential scheduling of activities as a Markov decision process (MDP) and employ a GNN based on the precedence graph for the state representation. Using a series of graph attention layers and a sum pooling mechanism, the authors determine a graph embedding which serves as part of the input for the subsequent action selection model.

While the research of \citet{CAI_deep_rl_resource_disruptions} focuses on the RCPSP with resource disruptions, they also show the efficacy of their proposed approach for the RCPSP.
Similar to \citet{Zhao_RCPSP_GNN_RL}, the authors rely on an MDP formulation and a GNN-based state representation, but use a graph isomorphism network followed by an average pooling operator to determine the graph embedding.

\citet{infantes2025learning_rcpsp} focus their research on the RCPSP with stochastic activity durations (SRCPSP). The novelty of their approach lies in how the state representation is based on the AoN-flow network proposed by \citet{ARTIGUES_aon_flow} and the corresponding inclusion of resource flow arcs. To determine the graph embedding, the authors use GATv2 layers in combination with a virtual pooling node, instead of the sum or mean pooling operators employed by \citet{Zhao_RCPSP_GNN_RL} and \citet{CAI_deep_rl_resource_disruptions}.

\citet{WANG_2026_dyn_het_graph} formulate the MRCPSP as an MDP and also encode the current scheduling state via a GNN. To account for the different execution modes of activities, the authors extend the initial precedence graph with additional mode nodes, thus opting for a heterogeneous graph representation. Their proposed GNN is based on the graph attention network to determine embeddings for activity nodes and mode nodes, which are subsequently aggregated via a custom sum-based pooling operator for the final graph embedding. Similar to \citet{Zhao_RCPSP_GNN_RL} and \citet{CAI_deep_rl_resource_disruptions}, the authors determine the selection probability for each eligible activity by concatenating the node embeddings and graph embedding, thus ensuring that both global scheduling state and local activity information are captured in the decision model.

In summary, we observe a very recent influx in works that incorporate learning via GNNs in their proposed scheduling algorithms. Considering the variety of GNN architectures developed however, it is also evident that there is no one-size-fits-all model. The specific implementation details heavily depend on both the problem variant and prediction task \citep{designspacegraphneural}. Yet, the rationale behind specific design choices often remains unclear.

\section{Methodology}
\label{sec:methodology}
This section establishes the methodological foundation of our research. Section~\ref{subsec:learning_task_loss_functions} introduces the three loss functions of our supervised learning approach, two of which are cost-sensitive with respect to the normalized makespan achieved on an instance, and Section~\ref{subsec:gnn_framework} presents the general GNN architecture, which combines a learned graph embedding with precomputed instance features from the literature.

\subsection{Learning Task and Loss Functions}
\label{subsec:learning_task_loss_functions}

Prior works have mostly framed the ASP for the RCPSP as a classification task, encoding the best-performing algorithms as a multi-hot vector and employing a cross-entropy-based loss function. However, this binary approach of only considering whether an algorithm $a$ achieves the lowest makespan on instance $p$ or not ignores the severity of misclassifications. From a theoretical perspective, optimizing for accuracy does not necessarily guarantee minimizing the average makespan across the considered instance set. Empirically however, the results of \citet{MESSELIS2014511} and \citet{GUO2021114116} suggest that a higher accuracy tends to also coincide with a lower average makespan, indicating that a classification approach may serve as a reasonable surrogate for the true objective outlined in Section~\ref{subsec:asp}.

In order to investigate this aspect further, we examine three methodological approaches to the considered learning task. All three approaches, i.e., classification, ranking and minimization of the average expected $\phi$, each employ an independently trained model that follows the same general architecture which we introduce in Section~\ref{subsec:gnn_framework}. For now it suffices to note that each model outputs a vector $\mathbf{z}\in \mathbb{R}^{|A|}$ that represents the raw scores for each candidate algorithm. We formulate all models in a way such that the highest predicted score determines the single algorithm that is selected during inference, i.e., $S(p) = \arg \max_{a \in A} z_{p,a}$. What distinguishes these models is the formulation of the training labels and the loss calculation, which we outline in the following.

First, we frame the learning task as a multi-label classification problem, where each instance $p$ is associated with a label set $Y_p \subseteq A$. Formally, $Y_p = \{a \in A : C_{\max}(p, a) = \min_{\alpha \in A} C_{\max}(p, \alpha)\}$, i.e., the set of algorithms achieving the lowest makespan on instance $p$. For learning purposes, $Y_p$ is encoded as a binary vector $\mathbf{y}_p \in \{0,1\}^{|A|}$, where each  component $y_{p,a}$ indicates whether algorithm $a$ belongs to $Y_p$. Rather than following a strict binary relevance approach and training a separate classifier for each candidate algorithm similar to \citet{GUO2021114116}, we develop a single model with $|A|$ output neurons, as is commonplace in deep learning literature. We then train the model with a BCE loss function, in which each output neuron is treated as a separate binary classification problem, while all outputs share the same underlying model. The per-instance loss is then defined as follows, where $\sigma$ denotes the sigmoid function.

\begin{equation}
    \begin{split}
    \mathcal{L}_p = {} & -\sum_{a \in A} \Big( y_{p,a} \cdot \log(\sigma(z_{p,a})) \iicolbreak
    + (1 - y_{p,a}) \cdot \log(1 - \sigma(z_{p,a})) \Big)
    \end{split}
\end{equation}

Second, we frame the learning task as a ranking problem, in which, for a given problem instance $p$, we seek to determine an order of the candidate algorithms. We follow the listwise ranking approach proposed by \citet{learning_to_rank_cao2007} where queries and documents correspond to instances and algorithms in our setting. We use the top one approach, which aligns well with our imposed restriction of only selecting a single, i.e., the highest-ranked, algorithm during inference. \citet{learning_to_rank_cao2007} show that in this particular setting, it is sufficient to formulate the loss function solely based on relevance scores of each instance-algorithm pair. In the context of the RCPSP, such a notion of relevance scores naturally exists in the form of the normalized makespan $\phi_{p,a}$ associated with each instance-algorithm pair. This induces a ranking over algorithms for each problem instance $p$ and, identical to the multi-label classification setting, has the desirable property of allowing ties. Contrary to the classification approach however, the label vector $\boldsymbol{\phi}_p$ now explicitly captures the differing makespans instead of treating all non-best algorithms equally. The per-instance loss $\mathcal{L}_p$ is then determined by the cross-entropy between the predicted and actual top one probability distributions. We let $\tilde{z}_{p,a}$ and $\tilde{\phi}_{p,a}$ denote the probabilities after applying the softmax function to the vector $\mathbf{z}_p$ and negated vector $\boldsymbol{\phi}_p$ respectively. Accordingly, $\tilde{z}_{p,a}$ represents the predicted probability of algorithm $a$ being the highest-ranked algorithm for instance $p$.

\begin{equation}
\label{eq:ranking_loss}
    \mathcal{L}_p = - \sum_{a \in A} \tilde{\phi}_{p,a} \cdot \log(\tilde{z}_{p,a})
\end{equation}

In our third approach, we train the model with a loss function that minimizes the expected value of the normalized makespans, which most closely aligns with the true objective outlined in Section~\ref{subsec:asp}. Following \citet{smith2006minimum}, we approximate the hard argmax selection of the model with a softmax function over the scores $\mathbf{z}_p$. We employ the same label vector $\boldsymbol{\phi}_p$ of achieved normalized makespans as in the ranking approach. In this case however, we omit the conversion of $\boldsymbol{\phi}_p$ to a probability distribution via the softmax function, so that the per-instance loss directly captures the expected normalized makespan of $p$:

\begin{equation}
\label{eq:enm_loss}
    \mathcal{L}_p = \sum_{a \in A} \phi_{p,a} \cdot \tilde{z}_{p,a}
\end{equation}

In the remainder of this paper, we refer to this loss function as ENM loss.

\subsection{Graph Neural Network Framework}
\label{subsec:gnn_framework}

For the development of our algorithm selection models, we focus on GNN-based models for the reasons provided in Section~\ref{sec:introduction}.  For clarity, we omit the problem index $p$ in the following.
We consider the previously introduced AoN representation $G=(V,E)$ alongside a node feature matrix $\mathbf{X} \in \mathbb{R}^{|V| \times d}$ as the inputs for the GNN models. Each node feature vector $\mathbf{x}_i \in \mathbb{R}^d$ consists of information contained in the problem instance itself, e.g., the duration of activity $i$, as well as additional precomputed activity features such as the earliest start time or progressive level of $i$. The full list of activity features is provided in Appendix~\ref{app:activity_features}.

The fundamental idea behind GNNs is to learn a function $F\colon (G, \mathbf{X}) \to \mathbb{R}^{|V| \times d_{out}}$ by iteratively updating each node feature vector through the aggregation of information from its local neighborhood. Each GNN layer corresponds to one such iteration, so that after $L$ stacked layers, each node $i \in V$ is assigned a new representation $\mathbf{z}_i \in \mathbb{R}^{d_{out}}$, i.e., a node embedding of predefined dimensionality $d_{out}$ \citep{hamilton2020graph}. We denote the hidden node representation of $i$ after layer $l$ as $\mathbf{h}_i^{(l)}$ with $\mathbf{h}_i^{(0)} =\mathbf{x}_i$ and $\mathbf{h}_i^{(L)}=\mathbf{z}_i$.  %

In the context of the considered instance-based ASP, however, we are concerned with a graph-level prediction task and ultimately seek to determine a function $F\colon (G, \mathbf{X}) \to \mathbb{R}^{|A|}$. This is accomplished in two consecutive steps. First, a permutation-invariant pooling function aggregates all node embeddings into an embedding $\mathbf{z}_G \in \mathbb{R}^{d_{out}}$ of the entire graph.

\begin{figure}[h!]
\centering
\begin{tikzpicture}[node distance=0.8cm and 0.8cm, >={Latex}, font=\archfont]

\node (p) {$p \in \mathcal{P}$};
\node[draw, align = center, below=1.2cm of p] (graph) {Graph \\ Construction};
\node[draw, align = center, right=\archgap of graph] (feat) {\archInst};
\node[draw, align = center, left=\archgap of graph] (n_feat) {\archAct};
\node[draw, align = center, below=of graph] (ml) {GNN Model};
\node[draw, align = center, below=of ml] (pooling) {Graph Pooling};
\node[draw, align = center, below=of pooling] (mlp) {Prediction Head};
\node[draw, below=of mlp] (arg) {$\arg\max$};
\node[below=of arg] (a) {$a \in \mathcal{A}$};

\coordinate (split) at ([yshift=-0.7cm]p.south);
\coordinate (toppad) at ([yshift=0.5cm]graph.north);

\draw[->] (p) -- (split) -| (graph);
\draw[->] (split) -| (feat);
\draw[->] (split) -| (n_feat);
\draw[->] (graph) -- node[right]{$G \in \mathcal{G}$} (ml);
\draw[->] (feat) -- node[right] (xflab) {$\mathbf{x}_f \in \mathbb{R}^{d_f}$} (feat |- mlp.east) -- (mlp.east);
\draw[->] (n_feat) -- node[right]{$\mathbf{X} \in \mathbb{R}^{|V|\times d}$} (n_feat |- ml.west) -- (ml.west);

\draw[->] ([xshift=-\archzshift]ml.south) -- ([xshift=-\archzshift]pooling.north);

\node at (ml.south) [yshift=-0.4cm] {$\cdots$};  %

\draw[->] ([xshift=\archzshift]ml.south) -- node[right, align=left]{\archzlabel} ([xshift=\archzshift]pooling.north);

\draw[->] (pooling) -- node[right]{$\mathbf{z}_G \in \mathbb{R}^{d_{out}}$} (mlp);
\draw[->] (mlp) -- node[right]{$\mathbf{z} \in \mathbb{R}^{|A|}$} (arg);
\draw[->] (arg) -- (a);

\begin{pgfonlayer}{background}
  \node[draw, dashed, inner sep=\archfitsep, fit=(toppad)(graph)(feat)(ml)(arg)(n_feat)\archfitextra,
        label={[anchor=north east, align = right]south east:{Selection Mapping \\ $S: \mathcal{P} \to \mathcal{A}$}}] {};
\end{pgfonlayer}

\end{tikzpicture}
\caption{Overall architecture of the proposed GNN}
\label{fig:gnn_architecture}
\end{figure}
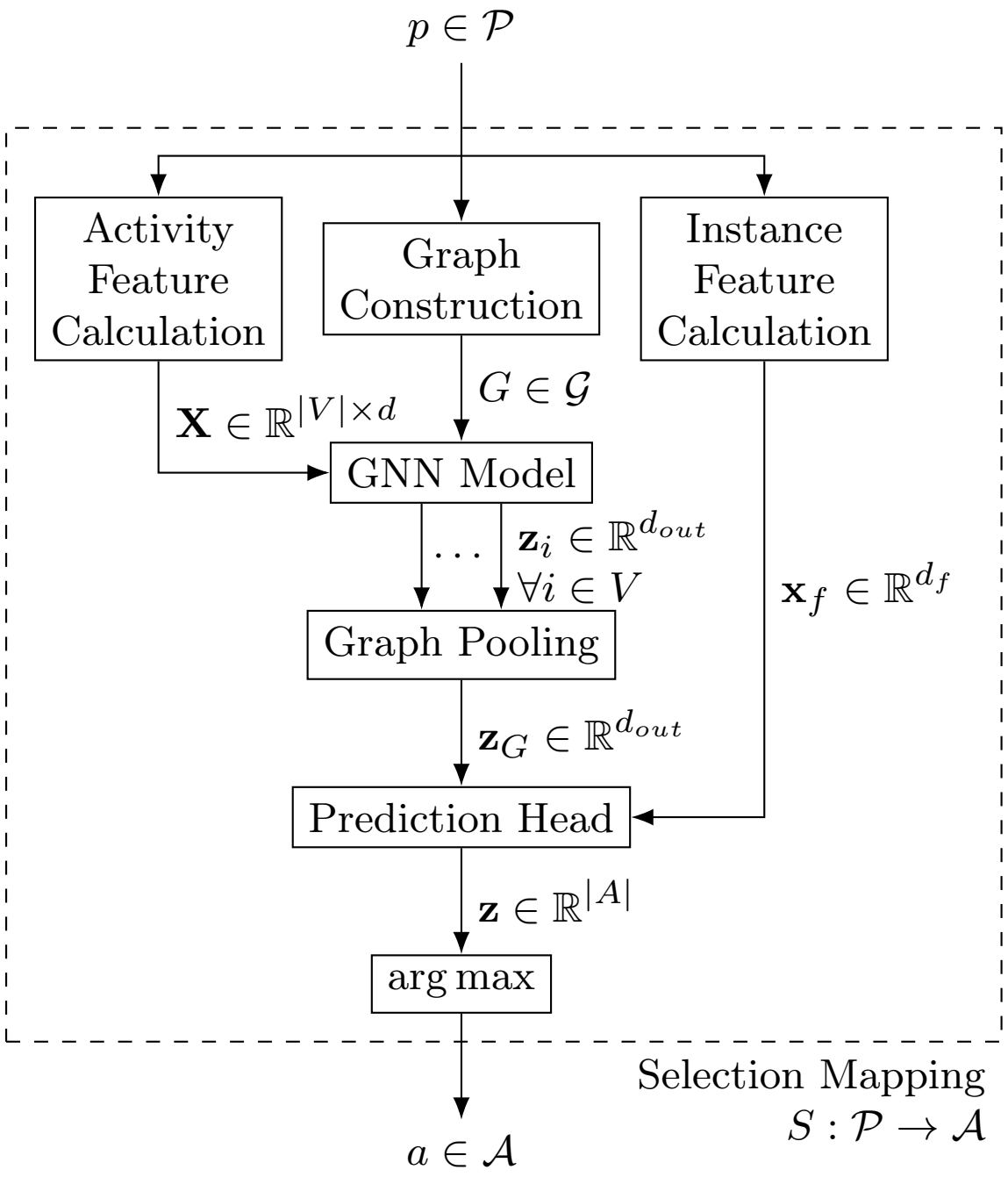

$\mathbf{z}_G$ thus represents a learned representation of the precedence graph and its associated activities' features. Nonetheless, we also seek to leverage the domain-specific information provided by traditional handcrafted RCPSP instance features. We therefore concatenate the graph embedding $\mathbf{z}_G$ with an instance feature vector $\mathbf{x}_f$ which consists of the RCPSP instance features described in Appendix~\ref{app:instance_features}. The final algorithm scores $\mathbf{z}\in \mathbb{R}^{|A|}$ are then determined via a subsequent multilayer perceptron (MLP). %
This succeeding MLP represents the prediction head of our overall architecture which is outlined in Figure~\ref{fig:gnn_architecture}. The architecture serves as a general template on how we approach the algorithm selection task for a given problem instance $p$ based on the precedence graph input $G$, the node feature matrix $\mathbf{X}$, and precomputed instance features $\mathbf{x}_f$. It should be noted that we introduced $G$ as the precedence graph of the problem instance, but the framework can easily be extended to account for different node types, e.g., resource nodes, and accordingly different relationship types. We present the concrete implementations of our proposed models in Section~\ref{subsec:gnn_architectures}.

The parameters of each of the GNN layers and of the prediction head are determined through supervised learning using a set of labeled training instances and with the loss functions given in Section~\ref{subsec:learning_task_loss_functions}. %

\section{Dataset and Algorithm Portfolios}
\label{sec:dataset}

\subsection{Priority Rules}
\label{subsec:priority_rules}

For the creation of the labeled dataset, we solve all problem instances with the 22 priority rules given in Table~\ref{tab:priority_rules}. These priority rules operate by assigning a priority value to each activity $i \in V$, which is then used with the serial SGS to determine the start time $S_i$ and thus a feasible solution for the considered problem instance. The rationale for choosing the serial SGS over the parallel SGS is the following. While most studies agree that the parallel SGS exhibits an on average better performance, it generates schedules that belong to the set of non-delay schedules which may exclude the optimal solution. In contrast, the serial SGS generates active schedules and thus covers a much larger search space, which is known to also include the optimal solution \citep{SPRECHER199594, KOLISCH1996_Serial_Parallel_revisited, kolisch2015shifts}. Additionally, we observe a much larger variance in the achieved solution qualities across the considered priority rules when used with the serial SGS compared to the parallel SGS, which further emphasizes the need for an algorithm selection approach when using the serial SGS.

\begin{table}[!htbp]
    \centering
    \setlength{\tabcolsep}{\prtabsep}
    \caption{Considered static priority rules, grouped by whether the activity with the maximum or minimum priority value is selected}
    \label{tab:priority_rules}
\begin{tabular}{N l Q}
        \toprule
        Priority Rule &  & Source \\
        \midrule
        \multicolumn{3}{l}{\textbf{max}} \\
        \midrule
        Cumulative Resource Equivalent Duration & CRED & \citet{Cooper_1976} \\
        Greatest Rank Positional Weight 1 & GRPW1 & \citet{Cooper_1976} \\
        Greatest Rank Positional Weight 2 & GRPW2 & \citet{AlvarezValdes1989} \\
        Longest Path Following & LPF & \citet{Cooper_1976} \\
        Longest Processing Time & LPT & \citet{Cooper_1976} \\
        Most Immediate Successors & MIS & \citet{Cooper_1976} \\
        Most Successors Per Level & MSPL & \citet{Cooper_1976} \\
        Most Total Successors & MTS & \citet{Cooper_1976} \\
        Product Of Priorities & POP & \citet{AlvarezValdes1989} \\
        Resource Equivalent Duration  & RED & \citet{pascoe1965experimental} \\
        Total Resource Demand & TRD & \citet{davis_and_patterson_1975} \\
        \midrule
        \multicolumn{3}{l}{\textbf{min}} \\
        \midrule
        Earliest Finish Time & EFT  & \citet{Cooper_1976} \\
        Earliest Start Time & EST  & \citet{Cooper_1976} \\
        Float Per Successor & FPS  & \citet{AlvarezValdes1989} \\
        Latest Finish Time & LFT & \citet{davis_and_patterson_1975} \\
        Least Immediate Successors & LIS  & \citet{Cooper_1976} \\
        Least Non-Related Jobs & LNRJ  & \citet{Cooper_1976} \\
        Latest Start Time & LST & \citet{Cooper_1976} \\
        Least Total Successors & LTS & \citet{Cooper_1976} \\
        Shortest Processing Time & SPT & \citet{davis_and_patterson_1975} \\
        Total Slack & SLK & \citet{davis_and_patterson_1975} \\

        \midrule
        Random & RND  & \citet{Cooper_1976} \\

        \bottomrule
    \end{tabular}
\end{table}

We apply all priority rules in a static fashion, i.e., the priorities of activities are not redetermined based on the partial schedule during the application of the SGS. The reason for this is twofold: First, it ensures a consistent computation time across priority rules, and thus keeps the number of scheduling passes a valid proxy for computation time, as is common in RCPSP literature. Second, it ensures that each activity is only assigned a single, non-changing priority value by each priority rule, which we then use as part of the activity node feature matrix $\mathbf{X}$. In our GNN-based approach, the priority values of activities are therefore not only used during the schedule generation, but also serve the additional purpose of representing instance information.

\subsection{Dataset}
\label{subsec:dataset}

Initially, we consider a set of $13{,}413$ RCPSP problem instances, stemming from established RCPSP benchmark sets which are specifically designed to cover a large range of the instance feature space. We discard a small subset of instances, 48 in total, as these either include no renewable resources at all or include at least one renewable resource with availability of 0.

Table~\ref{tab:instances} presents an overview of the considered instance sets, including the generators used for instance creation.

\begin{table*}[!tp]
\begin{center}\begin{threeparttable}%

\centering\small\setlength{\tabcolsep}{2.5pt}
\caption{Considered RCPSP instance sets}
\label{tab:instances}
\begin{tabular}{l l r l l}%

  \toprule
  Instance Set & Generator & Number of Instances & SBS & Source \\
  \midrule
  J30 & ProGen & 480  & LST & \citet{KOLISCH1997PSPLIB} \\
  J60 & ProGen & 480 & LST & \citet{KOLISCH1997PSPLIB} \\
  J90 & ProGen & 480 & LST & \citet{KOLISCH1997PSPLIB} \\
  J120 & ProGen & 600 & LST & \citet{KOLISCH1997PSPLIB} \\
  RG30 & RanGen2 & 1,800 & CRED & \citet{VANHOUCKE2008adequacy} \\
  RG300 & RanGen & 480 & CRED & \citet{debels2007decomposition} \\
  DC1 & ProGen/Max &  1,793 (1,800) & LST & \citet{vanhoucke2001maximizing} \\
  DC2 & RanGen & 720 & CRED & \citet{vanhoucke2010scatter} \\
  VNR & MT+ResGen & 1,740 (1,750) & GRPW1 & \citet{van2024summary}\\
  CV & custom\textsuperscript{a} & 623 & CRED & \citet{COELHO2020cv} \\
  sD & custom\textsuperscript{b} & 390 & LST & \citet{COELHO2023sD} \\
1kNetRes & MT+ResGen & 3,779 (3,810) & GRPW1 & \citet{VANHOUCKE2018netres}\\
  \bottomrule
  & & 13,365 (13,413) && \\
  \bottomrule
  \multicolumn{5}{@{}l}{\footnotesize\textsuperscript{a}The authors present a core procedure to modify existing RCPSP instances to increase hardness} \\
  \multicolumn{5}{@{}l}{\footnotesize\textsuperscript{b}The authors modify the core procedure and apply it to newly created instances with RanGen2} \\

\end{tabular}
\end{threeparttable}\end{center}
\end{table*}

Examining Table~\ref{tab:instances} reveals that the concept of algorithm complementarity also applies to the RCPSP and the set of considered priority rules. As shown by \citet{VANHOUCKE2008adequacy}, instances generated with the ProGen generator cover a specific part of the problem instance space, for which the LST rule appears to perform best. In contrast, instances generated with either RanGen variant appear to be best solved by the CRED rule, while instances generated with the MT+ResGen generator are best solved with the GRPW1 rule. These observations suggest the existence of an underlying structure in the problem instance space that an algorithm selection approach could exploit.

\subsection{Selection of Algorithm Portfolios}
\label{subsec:algorithm_portfolios}

In a preliminary study of the considered problem instance set, we investigate the performances of the priority rules, which serves two purposes.

First, we identify appropriate sizes of algorithm portfolios which we later use in our computational experiments. Here, we face conflicting objectives. When developing machine learning models, it is generally understood that the model size should be kept small. This is especially relevant in our case, where training data is limited and thus overly complex models tend to overfit. As outlined in Section~\ref{subsec:gnn_framework} however, including more algorithms in the candidate set $A$ directly increases model size. On the other hand, omitting certain algorithms from the candidate set may reduce the potential benefit that an algorithm selection approach offers. Specifically, we find that each of the 22 priority rules outperforms all remaining ones on at least one problem instance in our considered dataset.

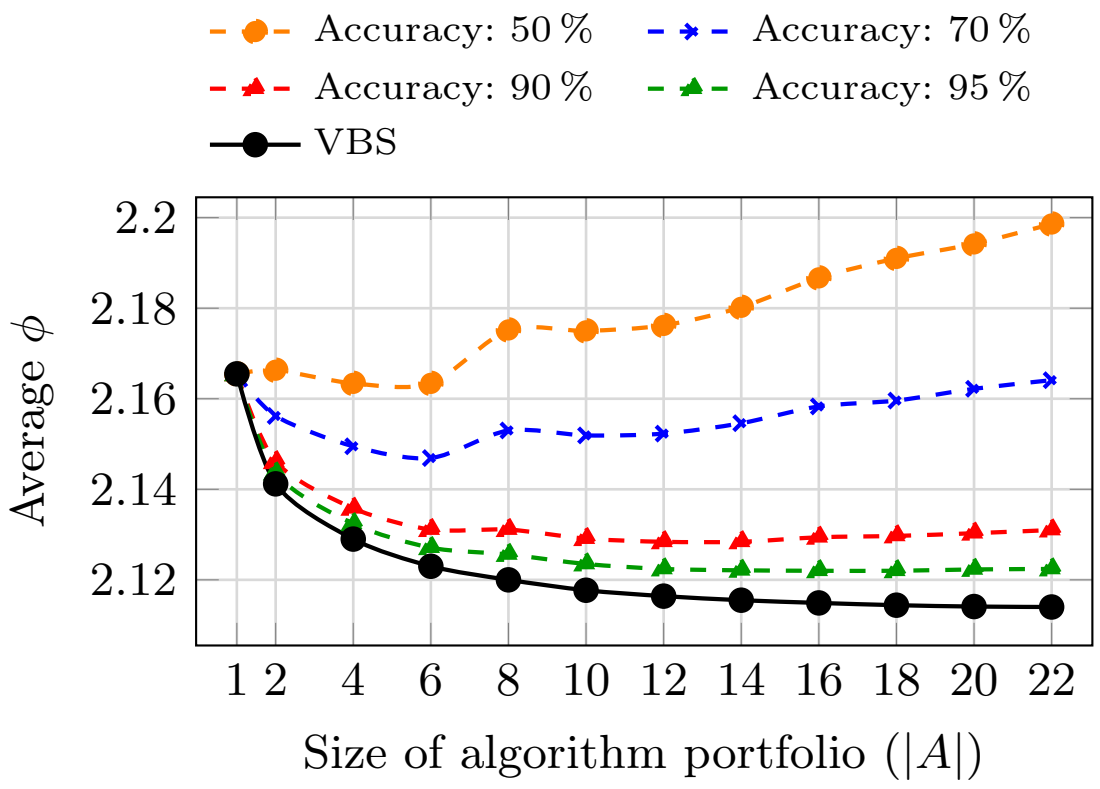
\begin{figure}[!htbp]
    \centering
    \begin{tikzpicture}
\begin{axis}[
    xlabel={Size of algorithm portfolio ($|A|$)},
    ylabel={Average normalized makespan ($\phi$)},
    grid=both,
    grid style = {line width=0.5pt, draw=gray!30},
    ymin=2.11,
    xtick={1,2,4,6,8,10,12,14,16,18,20,22},
    mark size=2pt,
    enlargelimits=0.05,
    tick label style={font=\small},
    label style={font=\small},
    legend style={font=\small},
    line width=1pt,
    portfoliofig,
]

\addplot[
    color=orange,
    mark=*,
    thick,
    dashed,
    smooth
]
coordinates {
(1, 2.1655)
(2, 2.1663)
(4, 2.1634)
(6, 2.1634)
(8, 2.1752)
(10, 2.1750)
(12, 2.1762)
(14, 2.1802)
(16, 2.1867)
(18, 2.1910)
(20, 2.1942)
(22, 2.1986)
};
\addlegendentry{Accuracy: 50\,\%}

\addplot[
    color=blue,
    mark=x,
    thick,
    dashed,
    smooth
]
coordinates {
(1, 2.1655)
(2, 2.1562)
(4, 2.1495)
(6, 2.1469)
(8, 2.1530)
(10, 2.1519)
(12, 2.1523)
(14, 2.1546)
(16, 2.1583)
(18, 2.1596)
(20, 2.1622)
(22, 2.1641)
};
\addlegendentry{Accuracy: 70\,\%}

\addplot[
    color=red,
    mark=triangle*,
    thick,
    dashed,
    smooth
]
coordinates {
(1, 2.1655)
(2, 2.1461)
(4, 2.1358)
(6, 2.1311)
(8, 2.1311)
(10, 2.1291)
(12, 2.1284)
(14, 2.1284)
(16, 2.1294)
(18, 2.1297)
(20, 2.1303)
(22, 2.1310)
};
\addlegendentry{Accuracy: 90\,\%}

\addplot[
    color=green!60!black,,
    mark=triangle*,
    thick,
    dashed,
    smooth
]
coordinates {
(1, 2.1655)
(2, 2.1436)
(4, 2.1324)
(6, 2.1271)
(8, 2.1256)
(10, 2.1235)
(12, 2.1224)
(14, 2.1221)
(16, 2.1220)
(18, 2.1220)
(20, 2.1223)
(22, 2.1224)
};
\addlegendentry{Accuracy: 95\,\%}

\addplot[
    color=black,
    mark=*,
    thick,
    smooth
]
coordinates {
    (1, 2.1655)
    (2, 2.1412)
    (4, 2.1290)
    (6, 2.1230)
    (8, 2.1200)
    (10, 2.1177)
    (12, 2.1164)
    (14, 2.1155)
    (16, 2.1149)
    (18, 2.1144)
    (20, 2.1141)
    (22, 2.1140)
};
\addlegendentry{VBS}

\end{axis}
\end{tikzpicture}

    \caption{Potential performance improvement of larger algorithm portfolios}
    \label{fig:algorithm_portfolio_size_and_uncertainty}
\end{figure}

Second, we identify which priority rules to include in each algorithm portfolio of a given size. Instead of creating an algorithm portfolio based on the quality of each priority rule in isolation, we examine how well priority rules perform in conjunction. For each possible size of an algorithm portfolio, i.e., $|A| \in \{1, ..., 22\}$, we determine the subset of the priority rules given in Section~\ref{subsec:priority_rules} that generates the lowest average $\phi$ when assuming a virtual best solver (VBS): $\mathrm{VBS}(p) = \arg \min_{a \in A}\phi_{p,a}$ \citep{kerschke2019automated}. E.g., when determining the theoretical best performance for an algorithm portfolio of size 2, we examine all $\binom{22}{2}$ combinations of priority rules. Figure~\ref{fig:algorithm_portfolio_size_and_uncertainty} shows the consistent decrease in average normalized makespan $\phi$ of the VBS as the algorithm portfolio size increases. More importantly however, it also reveals that the marginal benefit of a larger algorithm portfolio quickly diminishes.
Focusing on the VBS-curve, the $\phi$ of an algorithm portfolio of size 1 indicates the performance of the SBS, i.e., the priority rule with the best average performance, and thus represents an upper bound for any viable algorithm selection approach. Correspondingly, the $\phi$ of an algorithm portfolio of size 22 represents the best bound that is achievable with a perfect prediction model that considers all available priority rules. However, a large portion of this potential improvement of $\phi$ can be achieved with algorithm portfolios of much smaller sizes: An algorithm portfolio consisting of only four priority rules can theoretically already realize $70\,\%$ of the improvement potential, which increases to $95\,\%$ when considering 12 priority rules.

Figure~\ref{fig:algorithm_portfolio_size_and_uncertainty} also reveals the impact of increasing algorithm portfolio size on performance when considering the more realistic scenario of an imperfect prediction model.
While the theoretical VBS approach benefits from more available algorithms, any selection model in practice will be inaccurate to a certain extent. Including generally inferior algorithms in the algorithm portfolio that only perform well on a small subset of instances may thus lead to a deterioration of the metric $\phi$. We simulate this as follows: Given a prediction accuracy of, e.g.,  $90\,\%$, we assume that for a given problem instance, the model selects any of the best-performing algorithms with a probability of $90\,\%$. Otherwise, one of the remaining algorithms is selected uniformly at random, for which we use the expected value, i.e., the average normalized makespan of the remaining algorithms.

For our computational study, we therefore limit the considered algorithm portfolios as shown in Table~\ref{tab:algorithm_portfolios}.
All algorithm portfolios were determined based on their best VBS performance as outlined above.

\begin{table}[!h]%

\centering%
\caption{Algorithm portfolios used in the computational study}
\label{tab:algorithm_portfolios}
\begin{tabular}{l l l}%

  \toprule
  Size & Name & Algorithm Portfolio \\
  \midrule
    2 & $A_2$ & \{CRED, LST\} \\
    4 & $A_4$ & $A_2$ $\cup$ \{GRPW1, MSPL\} \\
    8 & $A_8$ & $A_4$ $\cup$ \{LFT, POP, EST, TRD \} \\
    12 & $A_{12}$ & $A_8$ $\cup$ \{FPS, SLK, GRPW2, MTS \} \\
  \bottomrule

\end{tabular}
\end{table}

We find that on some instances, all algorithms contained in the largest algorithm portfolio $A_{12}$ perform identically. Because every smaller portfolio is a subset of $A_{12}$, these instances exhibit no performance differences under any of the considered algorithm portfolios. Similarly to prior work in algorithm selection \citep{Xu_2008_SATzilla, Branch_and_Bound_GUO2023579}, we remove these instances from the dataset, as they provide no discriminative signal for the algorithm selection task, resulting in a smaller dataset of 10{,}984 problem instances. We apply this filtering to the whole dataset and thus before any subsequent splits into training, validation and test sets, which we outline in Section~\ref{sec:computational_study}. Note that the filtering criterion is always evaluated with respect to the portfolio $A_{12}$ regardless of the portfolio size used in a given experiment. This ensures that all experiments, including those with smaller algorithm portfolios, operate on an identical dataset.

To quantify the potential benefit of an algorithm selection approach, \citet{MESSELIS2014511} introduce the metrics of competitiveness ratio ($\mathrm{CR}$), equipotency ($\mathrm{EQ}$), reach ($\mathrm{RE}$), and potential impact ($\mathrm{PI}$). In their original definitions, the authors only consider the case of two competing algorithms. We adapt these metrics to our general setting of $|A| \geq 2$, by converting the multi-algorithm setting to a two-algorithm case in an OvR manner (cf.\ Appendix~\ref{app:proof_competitiveness}).

Table~\ref{tab:dataset_metrics} summarizes these metrics for both the initial and filtered datasets which we use in our computational study.

The $\mathrm{CR}$ and the $\mathrm{EQ}$, which only consider whether an algorithm performs best on a given instance, strongly indicate the usefulness of algorithm selection. Focusing our discussion on the filtered dataset, we observe that in the case of $A_{2}$, $30\,\%$ of the considered instances can be improved with an algorithm selection approach ($\mathrm{CR}$). As the algorithm portfolio size increases to 12, the $\mathrm{CR}$ and $\mathrm{EQ}$ reach $56\,\%$ and $87\,\%$ respectively.
In terms of magnitude rather than frequency of wins, the potential improvement of using an algorithm selection approach is small and remains below $3\,\%$ for all dataset-algorithm portfolio combinations. Increasing the number of considered algorithms from two ($\mathrm{PI} = 1.41\,\%$) to 12 ($\mathrm{PI} = 2.88\,\%$) merely doubles the $\mathrm{PI}$ while introducing the drawbacks associated with a larger algorithm portfolio size discussed in Section~\ref{subsec:algorithm_portfolios}.

\begin{table}[!htbp]
    \centering
    \caption{Improvement potential metrics for the considered dataset and algorithm portfolios}
    \label{tab:dataset_metrics}
    \begin{tabular}{ccr|rrrr}
        \toprule
        Filtering & $|P|$ & $|A|$ & $\mathrm{PI}$ (\%) & $\mathrm{CR}$ & $\mathrm{EQ}$ & $\mathrm{RE}$ \\
        \midrule
        \multirow{4}{*}{\xmark} & \multirow{4}{*}{13,365} & 2  & 1.14 & 0.25 & 0.48 & 0.52 \\
        && 4  & 1.71 & 0.37 & 0.73 & 0.50 \\
        && 8  & 2.15 & 0.44 & 0.84 & 0.52 \\
        && 12 & 2.32 & 0.46 & 0.87 & 0.53 \\
        \midrule
        \multirow{4}{*}{\cmark} & \multirow{4}{*}{10,984} & 2  & 1.41 & 0.30 & 0.48 & 0.63 \\
        && 4  & 2.12 & 0.45 & 0.73 & 0.61 \\
        && 8  & 2.66 & 0.53 & 0.84 & 0.63 \\
        && 12 & 2.88 & 0.56 & 0.87 & 0.64 \\
        \bottomrule
    \end{tabular}
\end{table}

\section{Computational Study}
\label{sec:computational_study}

This section presents our computational study, including the specific implementations of our proposed GNN-based learning models. In order to quantify the effectiveness of the GNN-based approach, we additionally consider the following baseline models: A DT for its interpretability \citep{MESSELIS2014511, GUO2021114116} and an SVM due to the strong performance exhibited in \citet{Data_Driven_Meta_Learning_CHU2023106290}. %

All GNNs are trained with the three loss functions proposed in Section~\ref{subsec:learning_task_loss_functions}. For the DT and the SVM, we however proceed as follows. We treat the problem as a classification task using the multi-hot label vector $\mathbf{y}_p$ as outlined in Section~\ref{subsec:learning_task_loss_functions}. Additionally, we treat the problem as a regression task where the label for an instance $p$ is given by the regret vector $\boldsymbol{\rho}_p$ with $\rho_{p,a} = \phi_{p,a} - \min_{\alpha \in A}\phi_{p, \alpha }$. Compared to directly regressing the vector $\boldsymbol{\phi}_p$ this approach restricts the regression target to the algorithm-specific component, omitting the component that is common to all algorithms within an instance. We remark that such a transformation is not required for the GNNs when employing the loss functions defined directly on $\boldsymbol{\phi}_p$ introduced in Section~\ref{subsec:learning_task_loss_functions} (Equation~\ref{eq:ranking_loss} and \ref{eq:enm_loss}). Here, the parameter gradients are unaffected by an offset of the label vector that is constant across the considered algorithm portfolio, and thus the learning dynamics remain unchanged.
For each of the DT approaches, we create a single DT whose leaf nodes determine the vector $\mathbf{z} \in \mathbb{R}^{|A|}$ of algorithm scores. For the SVMs, we instead generate $|A|$ independent models. In contrast to the graph-based approaches, DTs and SVMs only consider the instance feature vector $\mathbf{x}_f$. We repeat the study for each of the four predefined algorithm sets of sizes $|A| \in \{2,4,8,12\}$ presented in Section~\ref{subsec:algorithm_portfolios}. The reported performance metrics include the average normalized makespan $\phi$ and the accuracy, i.e., the fraction of instances $p$ for which the selected algorithm is contained in the set of best-performing algorithms $Y_p$ (cf. Section~\ref{subsec:learning_task_loss_functions}). We also report the gap-closed metric \citep{lindauer2017open}: $\frac{\phi_{\mathrm{SBS}} - \phi}{\phi_{\mathrm{SBS}} - \phi_{\mathrm{VBS}}}$.

In order to ensure a fair comparison of performances, we limit each model's selection to a single algorithm.

\subsection{Graph Neural Networks}
\label{subsec:gnn_architectures}
This section presents the three GNNs, which we consider in our computational study. While the first two models are solely based on the AoN representation of RCPSP instances, and thus only consider activity nodes,  our third approach is based on a graph representation with heterogeneous nodes: It extends the precedence graph by additionally including resource nodes and consequently multiple different edge types.
For all GNN models, our hyperparameter search includes the following optional GNN components, which we omit from the description of the message-passing layers below for clarity:

\begin{itemize}
    \item Node feature preprocessing: An MLP of variable depth and width that preprocesses the node feature vectors before the first layer of the GNN. If preprocessing is applied to $\mathbf{x}_i$, then $\mathbf{h}_i^{(0)} = \text{MLP}(\mathbf{x}_i)$, otherwise $\mathbf{h}_i^{(0)}=\mathbf{x}_i$.
    \item Normalization: GraphNorm \citep{cai2021graphnorm} layers which are applied to the node embeddings after each message-passing layer and before any nonlinearities.
    \item Dropout: dropout layer applied after the nonlinearity of each message-passing layer.
    \item Residual connection: optional skip connections \citep{he2016deep} that add the input of each message-passing layer to its output
\end{itemize}

The normalization, dropout and residual connection are applied in the following order, where $F^{(l)}(\cdot)$ denotes the message-passing function of layer~$l$:
\begin{equation}
\begin{split}
\mathbf{h}_i^{(l+1)} = {} & \mathbf{h}_i^{(l)} \iicolbreak
+ \text{Dropout}\!\Big(\text{ReLU}\big( \iicolbreak \text{GraphNorm}(F^{(l)}(\mathbf{h}_i^{(l)}))\big)\Big).
\end{split}
\end{equation}

We base our first GNN on the relational graph convolutional network (RGCN) proposed by \citet{schlichtkrull2018modeling_relational_data}. This choice is motivated by the relatively low count of learnable parameters while still allowing for the consideration of different relationships between nodes. The latter is especially relevant in the context of the RCPSP and its associated precedence graph: Omitting directionality in the message-passing graph would prevent an activity from distinguishing between successor and predecessor relationships during neighborhood aggregation. Alternatively, only considering the precedence constraints given by $E$ in their forward direction restricts the message passing to only occur downstream. This leaves upstream activities, such as the start activity, blind to the structural information contained in its neighborhood. To address these two aspects, we let each activity aggregate over both its predecessors and its successors, treating the two directions as distinct relation types. Each relation is assigned its own weight matrix in the neighborhood aggregation, so that an activity's predecessors and successors influence its representation through separate transformations. For brevity of notation, we define the set of precedence relations $\mathcal{R} = \{\mathrm{pred}, \mathrm{succ}\}$ and denote the neighbors of activity $i$ under relation $\omega \in \mathcal{R}$ as $\mathcal{N}_\omega(i)$, i.e., $\mathcal{N}_{\mathrm{pred}}(i) = \mathrm{Pred}(i)$ and $\mathcal{N}_{\mathrm{succ}}(i) = \mathrm{Succ}(i)$.

The message-passing function $F^{(l)}(\cdot)$ of our studied RGCN model is given by:

\begin{equation}
    F^{(l)}(\mathbf{h}_i^{(l)}) = \mathbf{W}_{\mathrm{self}}^{(l)} \mathbf{h}_i^{(l)}
    + \sum_{\omega \in \mathcal{R}} \sum_{j \in \mathcal{N}_\omega(i)} \mathbf{W}_{\omega}^{(l)} \mathbf{h}_j^{(l)}
\end{equation}

This RGCN represents our simplest approach to learning on the precedence graph. With message passing limited to three linear transformations per layer ($\mathbf{W}_{\text{self}}^{(l)}$, $\mathbf{W}_{\text{pred}}^{(l)}$, and $\mathbf{W}_{\text{succ}}^{(l)}$), the model has a comparatively low parameter count, which is advantageous given our limited training data. However, it weights all neighbors of a given relation type, e.g., all predecessors, equally during aggregation. To address this potential shortcoming, we extend the model with the attention mechanism proposed by \citet{brody2021GATv2}, which computes an attention coefficient $\alpha_{i,j}$ for each pair of neighboring nodes based on their current embeddings. We denote this GNN as a relational graph attention network (RGAT).

Consistent with the RGCN approach, we differentiate between successor and predecessor relations and therefore introduce separate query matrices $\mathbf{W}_{\omega}^{q,(l)}$ and attention vectors $\mathbf{a}_{\omega}^{(l)}$ for each relation $\omega \in \mathcal{R}$. The full message-passing function is then given by
\begin{equation}
    F^{(l)}(\mathbf{h}_i^{(l)}) = \mathbf{W}_{\mathrm{self}}^{(l)} \mathbf{h}_i^{(l)}
    + \sum_{\omega \in \mathcal{R}} \sum_{j \in \mathcal{N}_\omega(i)} \alpha_{i,j}^{\omega,(l)}\, \mathbf{W}_{\omega}^{(l)} \mathbf{h}_j^{(l)},
\end{equation}
where the attention coefficients are obtained via a softmax normalization over the respective neighborhood,
\begin{equation}
\label{eq:softmax_normalization}
    \alpha_{i,j}^{\omega,(l)} = \frac{\exp\!\left(e_{i,j}^{\omega,(l)}\right)}{\sum_{m \in \mathcal{N}_\omega(i)} \exp\!\left(e_{i,m}^{\omega,(l)}\right)}
\end{equation}
with
\begin{equation}
    \begin{split}
    e_{i,j}^{\omega,(l)} = {} & \big(\mathbf{a}_{\omega}^{(l)}\big)^{\!\top} \mathrm{LeakyReLU}\!\Big( \mathbf{W}_{\omega}^{q,(l)} \mathbf{h}_i^{(l)} \iicolbreak
    + \mathbf{W}_{\omega}^{(l)} \mathbf{h}_j^{(l)} \Big)
    \end{split}
\end{equation}

For our third GNN approach, we extend the input to the GNN to capture the resource-related information of a problem instance more explicitly. Recall that both the RGCN and the RGAT operate only on the precedence graph $G=(V,E)$ and activity node feature matrix $\mathbf{X}$ and therefore partly omit information contained in the original problem instance: Due to the varying number of resource types across our dataset, an activity's resource requirements $r_{i,k}$ cannot be directly encoded in the node feature vector $\mathbf{x}_i$. Instead, information regarding the resource-constrainedness of an instance is considered via statistical metrics for each activity and in the instance feature vector $\mathbf{x}_f$. It has however long been understood that potential resource conflicts are a major driver of instance difficulty and algorithm performance.

Similar to \citet{teichteil_2023_fast} and \citet{infantes2025learning_rcpsp}, we therefore extend the graph representation of a problem instance by including a separate resource node for each resource type $k$. We index these resource nodes by the resource set $K$ introduced in Section~\ref{subsec:rcpsp}. Associated with $K$ is the resource node feature matrix $\mathbf{X}_K$ which consists of the precomputed features given in Table~\ref{tab:resource_features}. The edge set $E_K = \{(i,k) \in V \times K : r_{i,k} > 0\}$ describes the relation between activities $V$ and resources $K$, where each edge has the edge feature $\tilde{r}_{i,k} = {r}_{i,k} \mathbin{/} R_k$. The resulting heterogeneous graph serves as the input to the RGAT-H model, which we outline below. Analogously to the previous two GNN models, we employ the approach of a multi-relational convolution \citep{schlichtkrull2018modeling_relational_data} but extend it to also consider the newly introduced relations between activity nodes and resource nodes. $F^{(l)}(\mathbf{h}_i^{(l)})$ denotes the convolution for the activity nodes ($i \in V$), while we use the subscript $K$ for the convolution $F_K^{(l)}(\mathbf{h}_k^{(l)})$ of resource nodes ($k \in K$). In the neighborhood aggregation mechanism, $\mathrm{Act}(k) = \{i \in V : (i,k) \in E_K\}$ denotes activities which require resource $k$ and $\mathrm{Res}(i) = \{k \in K : (i,k) \in E_K\}$ the resources which are required by activity $i$ (cf. definition of $\mathrm{Pred}(i)$ and $\mathrm{Succ}(i)$).

We extend the set of relations for activity nodes to $\mathcal{R}_H = \mathcal{R} \cup \{\mathrm{res}\}$ with $\mathcal{N}_{\mathrm{res}}(i) = \mathrm{Res}(i)$, so that the neighbors $j \in \mathcal{N}_\omega(i)$ may be either activity or resource nodes. The convolutions for activity nodes $i \in V$ and resource nodes $k \in K$ are then given by
\begin{align}
    F^{(l)}(\mathbf{h}_i^{(l)}) &= \mathbf{W}_{\mathrm{self}}^{(l)} \mathbf{h}_i^{(l)} \iicolbreakNN
    + \sum_{\omega \in \mathcal{R}_H} \sum_{j \in \mathcal{N}_\omega(i)} \alpha_{i,j}^{\omega,(l)}\, \mathbf{W}_{\omega}^{(l)} \mathbf{h}_j^{(l)}, \\
    F_K^{(l)}(\mathbf{h}_k^{(l)}) &= \mathbf{W}_{\mathrm{self},K}^{(l)} \mathbf{h}_k^{(l)} \iicolbreakNN
    + \sum_{i \in \mathrm{Act}(k)} \alpha_{k,i}^{\mathrm{act},(l)}\, \mathbf{W}_{\mathrm{act}}^{(l)} \mathbf{h}_i^{(l)}.
\end{align}

The normalized amount of required resources $\tilde{r}_{i,k}$ for each node pair $(i,k) \in E_K$ is considered in the calculation of the relation-specific attention coefficients $\alpha_{i,k}^{\mathrm{res},(l)}$ and $\alpha_{k,i}^{\mathrm{act},(l)}$. Equation~\ref{eq:attention_coefficient_res_neighborhood} provides an example for the computation of the raw attention logit $e_{i,k}^{\mathrm{res},(l)} $ between activity $i$ and resource $k$. The attention coefficients are determined via the subsequent softmax normalization over their respective neighborhoods (cf. Equation~\ref{eq:softmax_normalization}).

\begin{equation}
\label{eq:attention_coefficient_res_neighborhood}
\begin{split}
e_{i,k}^{\mathrm{res},(l)} = {} & \big(\mathbf{a}_{\mathrm{res}}^{(l)}\big)^{\top}\,
\mathrm{LeakyReLU}\Big(
\mathbf{W}_{\mathrm{res}}^{q,(l)} \mathbf{h}_i^{(l)} \iicolbreak
+ \mathbf{W}_{\mathrm{res}}^{(l)} \mathbf{h}_k^{(l)}
+ \mathbf{w}_{\mathrm{res}}^{(l)} \, \tilde{r}_{i,k}
\Big)
\end{split}
\end{equation}

Figure~\ref{fig:gnn_message_terms} illustrates the message-passing function $F^{(l)}(\mathbf{h}_i^{(l)})$ for activity~$1$. Each additional layer, i.e., each further application of the message-passing function, extends the receptive field of activity~$1$. Through the resource nodes, even a shallow GNN with only two layers allows messages to be exchanged between activities that require (and may therefore compete for) the same resource. In the provided example, this is shown by the activities $2$ and $3$, which are separated by three edges in the precedence graph, but only two edges via the shared resource node $K_1$.

\begin{figure}[!htbp]
    \centering
    \begin{tikzpicture}[
        >=Stealth,
        main/.style    = {draw, circle, minimum size=6.5mm, inner sep=1pt},
        square/.style  = {draw, rectangle, minimum size=6.5mm},
        prec/.style    = {->, black!45},                       %
        reso/.style    = {-, dashed, black!45},                %
        selfmsg/.style = {->, violet, thick},                  %
        predmsg/.style = {->, blue, thick, bend left=13},      %
        succmsg/.style = {->, red, thick, bend right=13},      %
        resmsg/.style  = {->, teal, thick, bend right=13}, %
    ]
    \node[main] (1) at (0,-1) {$0$};
    \node[main, fill=black!8] (2) at (2, 0) {$1$};
    \node[main] (3) at (2,-2) {$2$};
    \node[main] (4) at (4, 0) {$3$};
    \node[main] (5) at (4,-2) {$4$};
    \node[main] (6) at (6,-1) {$5$};
    \node[square] (R1) at (2,-4) {$K_1$};
    \node[square] (R2) at (3,-4) {$K_2$};

    \foreach \a/\b in {1/2, 2/4, 4/6, 1/3, 3/5, 5/6, 2/5}{
        \draw[prec] (\a) -- (\b);
    }
    \foreach \r/\a in {R1/3, R1/4, R1/5, R2/2, R2/4, R2/5}{
        \draw[reso] (\r) -- (\a);
    }

    \draw[selfmsg] (2) to[loop above, looseness=10] (2);
    \draw[predmsg] (1)  to (2);                          %
    \draw[succmsg] (4)  to (2);                          %
    \draw[succmsg] (5)  to (2);                          %
    \draw[resmsg]  (R2) to (2);                          %

    \end{tikzpicture}

    \[
\begin{aligned}
F(\mathbf{h}_1) ={}&
  \textcolor{violet}{\mathbf{W}_{\text{self}}\, \mathbf{h}_1}
  + \textcolor{blue}{\alpha_{1,0}^{\mathrm{pred}}\, \mathbf{W}_{\text{pred}}\, \mathbf{h}_0} \\
  &+ \textcolor{red}{\alpha_{1,3}^{\mathrm{succ}}\, \mathbf{W}_{\text{succ}}\, \mathbf{h}_3
     + \alpha_{1,4}^{\mathrm{succ}}\, \mathbf{W}_{\text{succ}}\, \mathbf{h}_4} \iicolbreakplain
  + \textcolor{teal}{\alpha_{1,K_2}^{\mathrm{res}}\, \mathbf{W}_{\text{res}}\, \mathbf{h}_{K_2}}
\end{aligned}
\]

\caption{Message terms in the update $F(\mathbf{h}_1)$ of activity node~1 for a single layer. The layer index $l$ is omitted for readability}
    \label{fig:gnn_message_terms}

\end{figure}

Table~\ref{tab:model_comparison} summarizes the key characteristics of the three GNNs which we include in our computational study. For the RGCN and the RGAT, the node embeddings obtained after the $L$ message-passing layers are pooled to determine the graph embedding $\mathbf{z}_G$ (cf. Section~\ref{sec:methodology}). In the RGAT-H, where activity nodes as well as resource nodes are present, each node type is pooled separately and concatenated afterwards to determine $\mathbf{z}_G$.

\begin{table}[!h]
\centering
\caption{Comparison of the three proposed GNNs}
\label{tab:model_comparison}
\setlength{\tabcolsep}{\tabmodelsep}
\begin{tabular}{lcccc}
\toprule
Model & \makecell{Multi-\\relational} & \tabneighborhead & \makecell{Resource\\nodes} & \makecell{Parameter\\count} \\
\midrule
RGCN  & \checkmark & & & Low \\
RGAT  & \checkmark & \checkmark & & Moderate \\
RGAT-H & \checkmark & \checkmark & \checkmark & High \\
\bottomrule
\end{tabular}
\end{table}

\subsection{Data Partitioning and Hyperparameter Search}
\label{subsec:hyperparameter_search}

The dataset, which we use for model training, validation and testing consists of the 10{,}984 problem instances described in Section~\ref{subsec:dataset}. We follow a 5-fold cross-validation approach, in which four folds serve as the training set while the held-out test fold is used to evaluate the model's performance. Accordingly, all results are reported as averages across the whole dataset.

For each of the models, we conduct a hyperparameter search, where the search space includes parameters that are associated with the learning behavior, but also includes architectural choices of the respective models~(cf. Section~\ref{subsec:gnn_architectures}). While the former includes parameters such as the learning rate, weight decay, and batch size, the latter concerns the design of the model, such as the number of GNN layers or the graph pooling operator. An example for the RGCN is given in Table~\ref{tab:hyperparameters_rgcn}.

\begin{table}[htbp]
    \centering
    \caption{Hyperparameter search space for the RGCN}
    \label{tab:hyperparameters_rgcn}
    \begin{tabular}{Hl}
        \toprule
        \multicolumn{2}{l}{Model Architecture (RGCN) Parameters} \\
        \midrule
        Number of GNN layers                        & $\{1, 2, 3\}$ \\
        Node embedding dimension~$d_{out}$          & $\{16, 32, 64, 128\}$ \\
        Pooling type                                & $\{\text{sum}, \text{mean}, \text{max}\}$ \\
        Node feature preprocessing MLP layers       & $\{0, 1, 2, 3\}$ \\
        Node feature preprocessing MLP width        & $\{16, 32, 64\}$ \\
        Instance feature preprocessing MLP layers   & $\{0, 1, 2, 3\}$ \\
        Instance feature preprocessing MLP width    & $\{16, 32, 64\}$ \\
        Prediction head MLP layers                  & $\{1, 2, 3\}$ \\
        Prediction head MLP width                   & $\{16, 32, 64, 128\}$ \\
        Graph normalization                         & $\{\text{yes}, \text{no}\}$ \\
        Residual connections                        & $\{\text{yes}, \text{no}\}$ \\
        Dropout rate                                & $[0, 0.5]$ \\
        \midrule
        \multicolumn{2}{l}{Learning Parameters} \\
        \midrule
        Batch size                                  & $\{64, 128, 256\}$ \\
        Learning rate                               & $[10^{-5}, 10^{-2}]$ \\
        Weight decay                                & $[10^{-5}, 10^{-2}]$ \\
        \bottomrule
    \end{tabular}
\end{table}

In order to assess a model's quality under a given hyperparameter configuration, we again use a 5-fold cross-validation approach. We further partition a given outer training set into five folds to obtain smaller inner training and validation sets. The performance of a given hyperparameter configuration is then determined by the average normalized makespan $\phi$ across the inner validation sets. In contrast to the canonical definition of nested cross-validation, however, we perform this hyperparameter tuning only on the first outer training set. This significantly reduces the computational effort and ensures that we obtain a single set of hyperparameters for a given model. As each hyperparameter configuration requires retraining the model from scratch, we limit the number of trials in the hyperparameter study to 50.

During the final training, we withhold $10\,\%$ of the outer training set which serves two purposes. First, this held-out subset is used to prevent overfitting by terminating training early once the loss on it has not improved for 10 consecutive epochs. Second, we use it to retrieve the model state that performs best on the evaluation metric $\phi$ over the course of training, before determining the final performance of the model on the yet unseen test set.

All experiments were conducted on a workstation with an AMD Ryzen 9 5900X CPU and an AMD Radeon RX 6800 XT GPU using ROCm 6.4. All GNNs are implemented in Python (3.10) using PyTorch (2.6) and the PyTorch Geometric (2.6) library \citep{fey2019fastgraphrepresentationlearning_PYG}. For the hyperparameter search, we use the Optuna (4.2) library \citep{akiba2019optuna}.

\section{Results}
\label{sec:results}

Table~\ref{tab:results_gnn} and Table~\ref{tab:results_baseline_models} summarize the results for the studied GNNs and baseline models, respectively.

In our full-factorial test design of the GNN study, we varied three different factors, i.e., loss function, message-passing mechanism and the number of algorithms in the portfolio. To investigate whether any of these significantly impact the model's performance in terms of $\phi$, we conduct a statistical test using a three-way repeated-measures ANOVA. We use a significance level of $0.05$ throughout.

\begin{resultstable}
  \centering
  \caption{Results for the GNN-based models per loss function and portfolio size}
  \label{tab:results_gnn}
  \resizebox{\linewidth}{!}{%
  \begin{tabular}{lc|ccccc|ccccc|ccccc}
   & & \multicolumn{5}{c|}{\textbf{Avg. $\phi$}} & \multicolumn{5}{c|}{\textbf{Accuracy (\%)}} & \multicolumn{5}{c}{\textbf{Gap closed (\%)}} \\
   & $|A|$ & \textbf{VBS} & \textbf{RGCN} & \textbf{RGAT} & \textbf{RGAT-H} & \textbf{SBS} & \textbf{VBS} & \textbf{RGCN} & \textbf{RGAT} & \textbf{RGAT-H} & \textbf{SBS} & \textbf{VBS} & \textbf{RGCN} & \textbf{RGAT} & \textbf{RGAT-H} & \textbf{SBS} \\
  \hline
  \multirow{4}{*}{\textbf{BCE}}
   & \textbf{2} & 2.1063 & 2.1266 & 2.1265 & 2.1263 & 2.1359 & 100.0 & 76.2 & 75.8 & 76.0 & 67.0 & 100.0 & 31.4 & 31.9 & 32.5 & 0.0 \\
   & \textbf{4} & 2.0916 & 2.1253 & 2.1258 & 2.1259 & 2.1359 & 100.0 & 60.8 & 60.3 & 60.4 & 52.0 & 100.0 & 23.8 & 22.9 & 22.5 & 0.0 \\
   & \textbf{8} & 2.0806 & 2.1260 & 2.1257 & 2.1257 & 2.1359 & 100.0 & 52.0 & 52.0 & 51.9 & 44.3 & 100.0 & 17.9 & 18.5 & 18.5 & 0.0 \\
   & \textbf{12} & 2.0761 & 2.1266 & 2.1259 & 2.1257 & 2.1359 & 100.0 & 48.7 & 48.8 & 48.9 & 41.4 & 100.0 & 15.5 & 16.8 & 17.1 & 0.0 \\
  \hline
  \multirow{4}{*}{\textbf{Ranking}}
   & \textbf{2} & 2.1063 & 2.1262 & 2.1271 & 2.1261 & 2.1359 & 100.0 & 76.0 & 75.1 & 75.9 & 67.0 & 100.0 & 32.9 & 29.6 & 33.1 & 0.0 \\
   & \textbf{4} & 2.0916 & 2.1261 & 2.1262 & 2.1268 & 2.1359 & 100.0 & 60.1 & 60.1 & 59.8 & 52.0 & 100.0 & 22.2 & 21.9 & 20.5 & 0.0 \\
   & \textbf{8} & 2.0806 & 2.1271 & 2.1270 & 2.1263 & 2.1359 & 100.0 & 51.1 & 51.1 & 51.4 & 44.3 & 100.0 & 15.9 & 16.0 & 17.4 & 0.0 \\
   & \textbf{12} & 2.0761 & 2.1264 & 2.1269 & 2.1263 & 2.1359 & 100.0 & 48.5 & 47.8 & 48.4 & 41.4 & 100.0 & 15.9 & 15.1 & 16.1 & 0.0 \\
  \hline
  \multirow{4}{*}{\textbf{ENM}}
   & \textbf{2} & 2.1063 & 2.1263 & 2.1264 & 2.1267 & 2.1359 & 100.0 & 76.1 & 76.0 & 76.1 & 67.0 & 100.0 & 32.6 & 32.0 & 31.2 & 0.0 \\
   & \textbf{4} & 2.0916 & 2.1258 & 2.1256 & 2.1260 & 2.1359 & 100.0 & 60.3 & 60.5 & 60.1 & 52.0 & 100.0 & 22.8 & 23.2 & 22.3 & 0.0 \\
   & \textbf{8} & 2.0806 & 2.1264 & \textbf{2.1248} & 2.1258 & 2.1359 & 100.0 & 51.2 & 52.4 & 51.6 & 44.3 & 100.0 & 17.3 & 20.0 & 18.4 & 0.0 \\
   & \textbf{12} & 2.0761 & 2.1256 & 2.1255 & 2.1258 & 2.1359 & 100.0 & 48.9 & 48.4 & 48.8 & 41.4 & 100.0 & 17.3 & 17.5 & 16.9 & 0.0 \\
  \hline
  \end{tabular}%
  }
\end{resultstable}

\begin{resultstable}
  \centering
  \caption{Results for baseline models per loss function and portfolio size}
  \label{tab:results_baseline_models}
  \resizebox{\ifdim\width>\linewidth\linewidth\else\width\fi}{!}{%
  \begin{tabular}{lc|cccc|cccc|cccc}
   & & \multicolumn{4}{c|}{\textbf{Avg. $\phi$}} & \multicolumn{4}{c|}{\textbf{Accuracy (\%)}} & \multicolumn{4}{c}{\textbf{Gap closed (\%)}} \\
   & $|A|$ & \textbf{VBS} & \textbf{DT} & \textbf{SVM} & \textbf{SBS} & \textbf{VBS} & \textbf{DT} & \textbf{SVM} & \textbf{SBS} & \textbf{VBS} & \textbf{DT} & \textbf{SVM} & \textbf{SBS} \\
  \hline
  \multirow{4}{*}{\textbf{Classification}}
   & \textbf{2}  & 2.1063 & 2.1280 & 2.1282 & 2.1359 & 100.0 & 74.9 & 75.1 & 67.0 & 100.0 & 26.7 & 26.1 & 0.0 \\
   & \textbf{4}  & 2.0916 & 2.1280 & 2.1270 & 2.1359 & 100.0 & 58.5 & 59.4 & 52.0 & 100.0 & 17.8 & 20.1 & 0.0 \\
   & \textbf{8}  & 2.0806 & 2.1282 & 2.1262 & 2.1359 & 100.0 & 50.6 & 51.3 & 44.3 & 100.0 & 14.0 & 17.5 & 0.0 \\
   & \textbf{12} & 2.0761 & 2.1292 & 2.1272 & 2.1359 & 100.0 & 47.5 & 48.9 & 41.4 & 100.0 & 11.2 & 14.6 & 0.0 \\
  \hline
  \multirow{4}{*}{\textbf{Regression}}
   & \textbf{2}  & 2.1063 & 2.1264 & 2.1281 & 2.1359 & 100.0 & 76.0 & 74.6 & 67.0 & 100.0 & 32.3 & 26.4 & 0.0 \\
   & \textbf{4}  & 2.0916 & 2.1274 & 2.1267 & 2.1359 & 100.0 & 59.2 & 59.8 & 52.0 & 100.0 & 19.1 & 20.8 & 0.0 \\
   & \textbf{8}  & 2.0806 & 2.1272 & 2.1264 & 2.1359 & 100.0 & 50.9 & 51.2 & 44.3 & 100.0 & 15.7 & 17.3 & 0.0 \\
   & \textbf{12} & 2.0761 & 2.1274 & 2.1258 & 2.1359 & 100.0 & 48.1 & 48.4 & 41.4 & 100.0 & 14.3 & 17.0 & 0.0 \\
  \hline
  \end{tabular}%
  }
\end{resultstable}

Of the three factors, only the loss function has a significant effect ($p < 0.001$, $\eta_p^2 = 0.0007$). Holm-corrected pairwise comparisons show that this effect is solely due to the ranking loss, which yields a significantly higher mean $\phi$ than both the BCE ($p = 0.002$) and the ENM loss ($p = 0.003$), whereas the latter two do not differ significantly ($p = 0.46$).

Neither the portfolio size ($p = 0.055$, $\eta_p^2 = 0.0003$) nor the architecture ($p = 0.73$, $\eta_p^2 < 0.0001$) affects the mean $\phi$ significantly. In particular, increasing the portfolio size beyond $|A| = 4$ yields no additional benefit. The mean $\phi$ of the GNNs remains virtually unchanged for $|A| = 4$, $8$ and $12$, and only the $|A| = 2$ configurations tend to perform slightly worse.

Similarly, the choice of the message-passing mechanism has practically no influence on performance. This can possibly be attributed to the availability of the full instance feature vector $\mathbf{x}_f$ in each of the studied models. If the graph component of the model carries no meaningful information for algorithm selection, the model can down-weight $\mathbf{z}_G$ during training and base its decision predominantly on $\mathbf{x}_f$. We further study the role of the graph component and the associated graph embedding $\mathbf{z}_G$ in Section~\ref{sec:ablation_study}.

Overall, all effects are negligible in size: even the largest one (loss function) lies an order of magnitude below the conventional threshold for a small effect ($\eta_p^2 \approx 0.01$). The design choices we studied therefore hardly affect the quality of the selections, as also suggested by the narrow range of results in Table~\ref{tab:results_gnn}.

We do, however, find that all GNNs significantly outperform the SBS: for each of the $36$ GNN configurations, we perform a separate one-sided paired $t$-test against the SBS. All $36$ configurations achieve a significantly lower mean $\phi$ than the SBS (all $p < 0.001$, also after Holm correction). The best performance of the GNN models is achieved by the RGAT, using the ENM loss and a portfolio size of $8$ with a mean $\phi$ of $2.1248$ compared to the $2.1359$ of the SBS. This translates to a mean absolute makespan of $133.81$ time units of this GNN compared to $134.64$ time units of the SBS across the $10{,}984$ studied instances.

Similar to the GNNs, all tabular baseline models outperform the SBS. Even a simple model, such as the DT, closes up to $32.3$\,\% of the possible performance gap to the VBS. We observe that both the DT and the SVM perform better when the learning problem is framed as a regression task, across almost all portfolio sizes. Penalizing algorithm predictions according to the incurred regret appears to benefit these models more than the GNNs.
When considering an algorithm portfolio of size two, we find that the DT outperforms the SVM in both the classification and regression setting. Interestingly, across all portfolio sizes, the DT achieves its lowest $\phi$ in the two-algorithm case. As portfolio size increases beyond two, the SVM consistently outperforms the DT and the lowest $\phi$ of all baseline models is achieved by the SVM using a regression approach and the largest portfolio size (avg. $ \phi =2.1258$).

To address the question whether the best-performing GNN achieves a significantly lower mean $\phi$ than the aforementioned SVM, we use a one-sided paired $t$-test.
The test confirms this ($p = 0.007$), with a mean difference in $\phi$ of $-0.0009$. The SVM achieves a mean makespan of $133.88$ time units on the whole dataset compared to the $133.81$ time units of the GNN and the effect is therefore small.
In fact, all performances of the prediction models fall within a narrow band of $ \phi =2.1248$ (RGAT, $|A|=8$, ENM loss) and $\phi = 2.1292$ (DT, $|A|=12$, classification).

\subsection{Stratified Study of Model Predictions}
\label{subsec:stratified_results}
In the following, we focus on the best-performing GNN model (RGAT, $|A|=8$, ENM loss). During its training, we observe a steep initial decline and subsequent early plateauing of the learning curve (cf.\ Appendix~\ref{subsec:learning_behavior}). This raises the question of whether the model relies on coarse, easy-to-learn signals only. Based on our preliminary investigation of the dataset (cf. Section~\ref{subsec:dataset}), we found that the best-performing single priority rule differs between the instance subsets. E.g., instances belonging to the J30 subset are on average best solved with the LST rule, while instances stemming from the RG30 subset are best solved with the CRED rule.  If the instance subset of each instance were known upfront and part of an instance's features, a simple subset-based SBS would achieve a performance similar to that of the trained models: Based on the training set, a priority rule for each instance subset is determined. This priority rule is then applied consistently to all instances of the same subset in the test set. This results in a $\phi$ of $2.1260$ ($18.0$\,\% gap closed) compared to the $2.1248$ ($20.0$\,\% gap closed) of the RGAT. We therefore study the predictions of the model stratified by instance subset.

Table~\ref{tab:model_choices_per_set_extended} shows for each instance subset, how often each priority rule is among the best rules (hollow bars) and how often the RGAT selects it (filled bars). The asterisk ($\ast$) indicates the true, i.e., determined on the test data, best priority rule for each instance subset. The right-hand columns show how the overall gain ($20.0$\,\% gap closed) over the SBS is composed.

\providecommand{\hb}{}\providecommand{\rs}{}\providecommand{\faintline}{}
\newlength{\barunit}\setlength{\barunit}{0.0240em}
\newlength{\barpad}\setlength{\barpad}{0.9em}
\newlength{\barw}\setlength{\barw}{0.62em}
\newlength{\bargap}\setlength{\bargap}{0pt}
\newlength{\barh}\newlength{\barhp}\newlength{\barhm}
\renewcommand{\hb}[3][]{%
  \setlength{\barh}{\dimexpr #2\barunit+0.4pt\relax}%
  \setlength{\barhp}{\dimexpr #3\barunit+0.4pt\relax}%
  \ifdim\barh>\barhp \setlength{\barhm}{\barh}\else\setlength{\barhm}{\barhp}\fi
  \makebox[\dimexpr 2\barw+\bargap\relax]{%
    \rlap{\raisebox{\dimexpr\barhm+1.5pt\relax}[0pt][0pt]{\makebox[\dimexpr 2\barw+\bargap\relax]{\scriptsize #1}}}%
    \textcolor{black!60}{\hbox{%
      \vrule width 0.4pt height \barh
      \vbox to \barh{\hrule width \dimexpr\barw-0.8pt\relax height 0.4pt\vfill\hrule width \dimexpr\barw-0.8pt\relax height 0.4pt}%
      \vrule width 0.4pt height \barh}}%
    \hspace{\bargap}%
    \textcolor{black!55}{\rule{\barw}{\barhp}}}}
\renewcommand{\rs}[1]{\rule[-0.35em]{0pt}{\dimexpr #1\barunit+\barpad\relax}}
\renewcommand{\faintline}{\noalign{{\color{black!15}\hrule height 0.3pt}}}
\begin{table*}[!tp]
\begin{center}\begin{threeparttable}
\centering
\caption{Distribution of the best and the selected priority rules per instance set (RGAT, ENM loss, $\lvert A\rvert = 8$)}
\label{tab:model_choices_per_set_extended}
\setlength{\tabcolsep}{2pt}
\begin{tabular}{@{}l r *{8}{c} @{\hspace{6pt}{\color{black!35}\vrule width 0.4pt}\hspace{6pt}} r r@{}}
\toprule
Instance set & $n$ & \textsc{cred} & \textsc{grpw1} & \textsc{lst} & \textsc{lft} & \textsc{mspl} & \textsc{pop} & \textsc{est} & \textsc{trd} & Gap closed (\%) & pp \\
\midrule
J30 & 356 & \hb{38.8}{1.4} & \hb{45.2}{5.9} & \hb[$\ast$]{53.1}{90.7} & \hb{45.2}{1.1} & \hb{32.3}{0.8} & \hb{31.5}{0.0} & \hb{13.5}{0.0} & \hb{13.5}{0.0} & 29.2 & 0.9 \rs{90.7}\\
\faintline
J60 & 360 & \hb{46.7}{0.0} & \hb{48.6}{0.8} & \hb[$\ast$]{63.1}{96.4} & \hb{51.4}{2.8} & \hb{35.6}{0.0} & \hb{28.6}{0.0} & \hb{5.6}{0.0} & \hb{8.3}{0.0} & 43.9 & 1.0 \rs{96.4}\\
\faintline
J90 & 357 & \hb{50.4}{0.0} & \hb{56.3}{0.0} & \hb[$\ast$]{71.7}{98.6} & \hb{57.1}{1.4} & \hb{44.5}{0.0} & \hb{35.3}{0.0} & \hb{3.9}{0.0} & \hb{7.8}{0.0} & 60.6 & 1.2 \rs{98.6}\\
\faintline
J120 & 600 & \hb{25.3}{0.0} & \hb{35.2}{0.0} & \hb[$\ast$]{53.2}{96.3} & \hb{33.5}{3.7} & \hb{17.0}{0.0} & \hb{10.7}{0.0} & \hb{0.3}{0.0} & \hb{1.3}{0.0} & 56.1 & 2.7 \rs{96.3}\\
\faintline
RG30 & 1,708 & \hb[$\ast$]{52.6}{56.0} & \hb{46.7}{27.0} & \hb{46.8}{16.9} & \hb{33.3}{0.1} & \hb{34.6}{0.0} & \hb{33.9}{0.0} & \hb{10.8}{0.0} & \hb{8.8}{0.0} & $-2.1$ & $-0.2$ \rs{56.0}\\
\faintline
RG300 & 452 & \hb[$\ast$]{34.1}{77.9} & \hb{27.0}{7.5} & \hb{24.1}{14.6} & \hb{8.4}{0.0} & \hb{11.3}{0.0} & \hb{13.1}{0.0} & \hb{3.1}{0.0} & \hb{2.9}{0.0} & 5.9 & 0.3 \rs{77.9}\\
\faintline
DC1 & 1,667 & \hb{43.2}{3.0} & \hb{47.8}{18.4} & \hb[$\ast$]{51.3}{58.6} & \hb{50.6}{14.9} & \hb{39.7}{5.1} & \hb{30.0}{0.0} & \hb{15.9}{0.0} & \hb{13.4}{0.0} & 29.9 & 4.7 \rs{58.6}\\
\faintline
DC2 & 605 & \hb[$\ast$]{30.2}{61.8} & \hb{27.6}{14.7} & \hb{30.4}{23.5} & \hb{15.5}{0.0} & \hb{18.3}{0.0} & \hb{19.0}{0.0} & \hb{8.8}{0.0} & \hb{10.1}{0.0} & 4.6 & 0.4 \rs{61.8}\\
\faintline
VNR & 1,214 & \hb{52.9}{31.0} & \hb[$\ast$]{53.7}{45.6} & \hb{52.9}{23.2} & \hb{43.4}{0.1} & \hb{42.5}{0.1} & \hb{39.5}{0.0} & \hb{15.0}{0.0} & \hb{12.3}{0.0} & 4.3 & 0.4 \rs{53.7}\\
\faintline
CV & 623 & \hb[$\ast$]{45.3}{98.2} & \hb{24.1}{0.6} & \hb{17.8}{1.1} & \hb{7.5}{0.0} & \hb{6.7}{0.0} & \hb{24.6}{0.0} & \hb{3.4}{0.0} & \hb{10.3}{0.0} & 0.6 & 0.0 \rs{98.2}\\
\faintline
sD & 390 & \hb{14.6}{23.1} & \hb{17.7}{2.1} & \hb[$\ast$]{52.3}{74.9} & \hb{14.6}{0.0} & \hb{4.1}{0.0} & \hb{5.1}{0.0} & \hb{0.5}{0.0} & \hb{0.3}{0.0} & 68.1 & 7.2 \rs{74.9}\\
\faintline
1kNetRes & 2,652 & \hb{48.9}{24.8} & \hb[$\ast$]{52.5}{57.3} & \hb{48.0}{17.9} & \hb{41.4}{0.0} & \hb{41.6}{0.0} & \hb{28.8}{0.0} & \hb{21.7}{0.0} & \hb{14.3}{0.0} & 6.9 & 1.5 \rs{57.3}\\
\midrule
\textbf{All} & \textbf{10,984} & \hb{44.3}{31.6} & \hb{44.5}{27.3} & \hb{47.1}{37.6} & \hb{36.6}{2.7} & \hb{32.7}{0.8} & \hb{28.0}{0.0} & \hb{12.6}{0.0} & \hb{10.5}{0.0} & \textbf{20.0} & \textbf{20.0} \rs{47.1}\\
 & {\scriptsize selected} & {\scriptsize\bfseries 31.6} & {\scriptsize\bfseries 27.3} & {\scriptsize\bfseries 37.6} & {\scriptsize\bfseries 2.7} & {\scriptsize\bfseries 0.8} & {\scriptsize\bfseries 0.0} & {\scriptsize\bfseries 0.0} & {\scriptsize\bfseries 0.0} & & \\
 & {\scriptsize\color{black!60} best} & {\scriptsize\color{black!60}44.3} & {\scriptsize\color{black!60}44.5} & {\scriptsize\color{black!60}47.1} & {\scriptsize\color{black!60}36.6} & {\scriptsize\color{black!60}32.7} & {\scriptsize\color{black!60}28.0} & {\scriptsize\color{black!60}12.6} & {\scriptsize\color{black!60}10.5} & & \\
\bottomrule
\end{tabular}
\end{threeparttable}\end{center}
\end{table*}

For each instance subset, the model most frequently predicts the priority rule that also achieves the lowest $\phi$ on the considered subset. This is especially evident in the PSPLIB (J30, J60, J90, J120) and sD instances, where the model consistently deviates from the SBS (CRED) and almost exclusively predicts the LST rule. These subsets also account for a large share of the model's improvement over the SBS ($13.0$\,percentage points (pp) of $20.0$\,\% gap closed), where the sD subset is of particular importance: Even though it contains only 390 of the considered 10{,}984 instances (approximately $3.6$\,\%) it contributes over a third ($7.2$\,pp) of the performance gain. This can be attributed to the poor fit of the CRED rule on this subset, which achieves the lowest makespan on only $15\,\%$ of these instances.

The DC1 instances account for the second-largest contribution to the prediction model's performance gain over the SBS ($4.7$\,pp gap closed). In the previously discussed instance sets, the model appears to correctly identify the set membership of an instance and then predominantly applies the LST rule. For the DC1 set, the picture is more nuanced. Even though the LST still represents the most predicted priority rule, the model utilizes five out of eight different rules to a noticeable extent.
Overall, however, we find that the model concentrates on very few priority rules and does not fully utilize the improvement potential of the large algorithm portfolio: on the whole dataset, LST, CRED and GRPW1 account for $96.5\,\%$ of the selected rules, while POP, EST and TRD are never selected.

The stratification by instance set reveals that the majority of the model's performance gain stems from a few instance sets where a consistently applied LST rule outperforms the SBS. In the following, we investigate whether the model also deviates from the SBS on individual instances where the potential gain is largest. We stratify the results by regret of the SBS, namely $\rho_{p,\mathrm{SBS}} = \phi_{p,\mathrm{SBS}} - \min_{\alpha \in A} \phi_{p,\alpha}$ (cf. also Section~\ref{sec:computational_study}).
The results are shown in Figure~\ref{fig:stratified_by_regret}. We also include the results for the RGAT model, $|A|=8$, with the BCE loss function to further study the impact of the proposed ENM loss function.

\begin{figure*}[!tp]
    \centering
\begin{tikzpicture}
\begin{axis}[
    width=12cm, height=7cm,
    ybar, bar width=20pt,
    xmin=-0.6, xmax=3.6, xtick={0,1,2,3},
    xticklabels={{$(0,\,0.1]$\\[1pt]{\scriptsize $n=3{,}889$}}, {$(0.1,\,0.2]$\\[1pt]{\scriptsize $n=1{,}436$}},
                 {$(0.2,\,0.3]$\\[1pt]{\scriptsize $n=560$}}, {$>0.3$\\[1pt]{\scriptsize $n=228$}}},
    xticklabel style={align=center, font=\small},
    ylabel={Number of instances},
    ymin=0, ymax=4500,
    axis y line*=left, axis x line*=bottom,
    scaled y ticks=false, yticklabel style={/pgf/number format/.cd, fixed, 1000 sep={{,}}},
]
\addplot[fill=black!12, draw=black!40] coordinates {(0,3889) (1,1436) (2,560) (3,228)};
\end{axis}
\begin{axis}[
    width=12cm, height=7cm,
    xmin=-0.6, xmax=3.6, xtick=\empty,
    ymin=0, ymax=50,
    axis y line*=right, axis x line=none,
    ylabel={Gap closed (\%)},
    clip=true,
    legend style={font=\scriptsize, draw=none,
                  at={(0.5,1.03)}, anchor=south},
    legend cell align=left, legend columns=3,
]
\addplot[very thick, black, solid, mark=*, mark size=1.7pt]          coordinates {(0,20.51) (1,30.80) (2,32.59) (3,36.50)};
\addlegendentry{RGAT (ENM)}
\addplot[very thick, black!70, dashed, mark=square*, mark size=1.6pt, mark options={solid}] coordinates {(0,22.13) (1,28.99) (2,29.65) (3,31.30)};
\addlegendentry{RGAT (BCE)}
\addplot[very thick, black!50, densely dotted, mark=triangle*, mark size=2pt, mark options={solid}] coordinates {(0,-82.05) (1,-5.92) (2,6.72) (3,18.76)};
\addlegendentry{Random selection}
\node[font=\scriptsize, text=black!55, anchor=south] at (axis cs:0,0.6) {$\downarrow$\,$-82.0\,\%$};
\node[font=\scriptsize, text=black!55, anchor=south] at (axis cs:1,0.6) {$\downarrow$\,$-5.9\,\%$};
\end{axis}
\begin{axis}[
    width=12cm, height=7cm,
    xmin=-0.6, xmax=3.6, ymin=0, ymax=1,
    hide axis, clip=false,
]
\draw[black!25, line width=0.3pt] ([yshift=-1.20cm]axis cs:-0.6,0) -- ([yshift=-1.20cm]axis cs:3.6,0);
\node[font=\scriptsize\itshape, anchor=west] at ([yshift=-1.45cm]axis cs:-0.6,0) {Contribution to the overall gap closed (pp)};
\node[font=\scriptsize, anchor=east, text=black!70] at ([yshift=-1.85cm]axis cs:-0.6,0) {ENM};
\node[font=\scriptsize, text=black] at ([yshift=-1.85cm]axis cs:0,0) {6.3};
\node[font=\scriptsize, text=black] at ([yshift=-1.85cm]axis cs:1,0) {10.3};
\node[font=\scriptsize, text=black] at ([yshift=-1.85cm]axis cs:2,0) {7.2};
\node[font=\scriptsize, text=black] at ([yshift=-1.85cm]axis cs:3,0) {5.1};
\node[font=\scriptsize, anchor=east, text=black!70] at ([yshift=-2.25cm]axis cs:-0.6,0) {BCE};
\node[font=\scriptsize, text=black] at ([yshift=-2.25cm]axis cs:0,0) {6.8};
\node[font=\scriptsize, text=black] at ([yshift=-2.25cm]axis cs:1,0) {9.7};
\node[font=\scriptsize, text=black] at ([yshift=-2.25cm]axis cs:2,0) {6.6};
\node[font=\scriptsize, text=black] at ([yshift=-2.25cm]axis cs:3,0) {4.4};
\draw[black!15, line width=0.3pt] ([yshift=-2.45cm]axis cs:-0.6,0) -- ([yshift=-2.45cm]axis cs:3.6,0);
\node[font=\scriptsize\itshape, anchor=west] at ([yshift=-2.70cm]axis cs:-0.6,0) {Deviates from the SBS (\% of instances)};
\node[font=\scriptsize, anchor=east, text=black!70] at ([yshift=-3.10cm]axis cs:-0.6,0) {ENM};
\node[font=\scriptsize, text=black] at ([yshift=-3.10cm]axis cs:0,0) {72.4\,\%};
\node[font=\scriptsize, text=black] at ([yshift=-3.10cm]axis cs:1,0) {57.2\,\%};
\node[font=\scriptsize, text=black] at ([yshift=-3.10cm]axis cs:2,0) {53.6\,\%};
\node[font=\scriptsize, text=black] at ([yshift=-3.10cm]axis cs:3,0) {51.8\,\%};
\node[font=\scriptsize, anchor=east, text=black!70] at ([yshift=-3.50cm]axis cs:-0.6,0) {BCE};
\node[font=\scriptsize, text=black] at ([yshift=-3.50cm]axis cs:0,0) {69.9\,\%};
\node[font=\scriptsize, text=black] at ([yshift=-3.50cm]axis cs:1,0) {51.9\,\%};
\node[font=\scriptsize, text=black] at ([yshift=-3.50cm]axis cs:2,0) {44.6\,\%};
\node[font=\scriptsize, text=black] at ([yshift=-3.50cm]axis cs:3,0) {41.2\,\%};
\draw[black!15, line width=0.3pt] ([yshift=-3.70cm]axis cs:-0.6,0) -- ([yshift=-3.70cm]axis cs:3.6,0);
\node[font=\scriptsize\itshape, anchor=west] at ([yshift=-3.95cm]axis cs:-0.6,0) {Strictly better than the SBS, given a deviation from the SBS (\% of deviations)};
\node[font=\scriptsize, anchor=east, text=black!70] at ([yshift=-4.35cm]axis cs:-0.6,0) {ENM};
\node[font=\scriptsize, text=black] at ([yshift=-4.35cm]axis cs:0,0) {54.6\,\%};
\node[font=\scriptsize, text=black] at ([yshift=-4.35cm]axis cs:1,0) {75.3\,\%};
\node[font=\scriptsize, text=black] at ([yshift=-4.35cm]axis cs:2,0) {80.3\,\%};
\node[font=\scriptsize, text=black] at ([yshift=-4.35cm]axis cs:3,0) {90.7\,\%};
\node[font=\scriptsize, anchor=east, text=black!70] at ([yshift=-4.75cm]axis cs:-0.6,0) {BCE};
\node[font=\scriptsize, text=black] at ([yshift=-4.75cm]axis cs:0,0) {56.8\,\%};
\node[font=\scriptsize, text=black] at ([yshift=-4.75cm]axis cs:1,0) {77.6\,\%};
\node[font=\scriptsize, text=black] at ([yshift=-4.75cm]axis cs:2,0) {85.6\,\%};
\node[font=\scriptsize, text=black] at ([yshift=-4.75cm]axis cs:3,0) {92.6\,\%};
\end{axis}
\end{tikzpicture}
    \caption{Stratification by regret (RGAT, ENM and BCE loss, $\lvert A\rvert = 8$)}
    \label{fig:stratified_by_regret}
\end{figure*}

We find that, compared to the BCE loss, the model with the ENM loss function closes a noticeably larger share of the gap to the VBS in the high-regret strata ($36.5\,\%$ vs. $31.3\,\%$ when regret is $>0.3$). This is consistent with the design of our ENM loss function, which takes into account the cost (in terms of normalized makespan) of misclassifications. In contrast, the BCE loss performs slightly better on low-regret instances (regret $\in (0, 0.1]$), although the difference to the ENM loss is small ($22.1\,\%$ vs. $20.5\,\%$).

We also acknowledge that the increase in gap closed across the strata is partly due to the construction of the regret metric and therefore also include the gap closed of a random choice approach, assuming  a makespan equal to the average of all 8 considered algorithms, for reference.

Interestingly, for both the ENM and BCE loss function, the model deviates less frequently from the SBS on instances when the regret, and thus the potential gain of algorithm selection, is highest. Focusing on the ENM loss function, the model deviates from the SBS on $72.4\,\%$ of the instances in the low-regret stratum; however, only $54.6\,\%$ of these deviations improve upon the SBS. Due to the limited improvement potential of these instances, the overall contribution ($6.3$\,pp gap closed) to the model's performance is small, especially when considering how overrepresented these instances are in the dataset ($n=3{,}889$).
In the high-regret stratum ($>0.3$), the model deviates from the SBS on only $51.8\,\%$ of the instances. However, the predictions become much more precise: $90.7\,\%$ of the model's deviations from the SBS result in a makespan improvement, considerably more than for a random selection ($63.4\,\%$). While the number of high-regret instances is small ($n=228$), they account for a disproportionately large share ($5.1$\,pp) of the overall gap closed.

Similar to the instance set stratification, we find that the majority of the prediction model's performance stems from a small subset of high-regret instances. The $788$ instances with a regret above $0.2$ represent only $7.2\,\%$ of all instances, but account for $12.3$\,pp of the model's $20.0\,\%$ gap closed. At the same time, the dataset is dominated by instances where the potential gain is small or zero: Not shown in Figure~\ref{fig:stratified_by_regret} is the large ($n=4{,}871$) group of zero-regret instances. On these instances, deviating from the SBS cannot improve upon it, and the net effect of these instances is detrimental to our model's gap closed metric ($-8.8$\,pp).

\section{Ablation Study}
\label{sec:ablation_study}

To further examine the effectiveness of our proposed GNN architecture, we conduct an ablation study, exclusively focusing on the best-performing GNN, i.e., the RGAT model with the ENM loss function and the algorithm portfolio consisting of eight priority rules. In this study, we investigate the impact on performance of both the whole set of instance features ($\mathbf{x}_f$) and the input graph ($G, \mathbf{X}$) separately.

As outlined in Section~\ref{subsec:gnn_framework}, our proposed architecture consists of two parallel, independent branches, whose outputs feed into the subsequent prediction head. By retraining the model with one branch removed at a time, we determine whether similar performances can be achieved with a simplified neural architecture, which either fully omits all precomputed instance features or alternatively the precedence graph in its entirety. To ensure a fair comparison of performances, we do not reuse the hyperparameters determined for the GNN. Instead, for each of the two new models, we employ the same hyperparameter search as outlined in Section~\ref{subsec:hyperparameter_search}. We denote as  $\mathrm{RGAT}(G,\mathbf{X})$ the GNN that omits the instance feature vector $\mathbf{x}_f$ and exclusively uses the precedence graph $G$ and the node feature matrix $\mathbf{X}$. Analogously, we denote as $\mathrm{MLP}(\mathbf{x}_f)$  the model which exclusively uses the instance feature vector $\mathbf{x}_f$.

Additionally, we report the following results: To assess how much the trained RGAT relies on each of the two inputs as a whole, we perform an inference-time ablation. For each instance, we either swap its entire attributed input graph, i.e., $\mathbf{X}$ and $G$ with that of a randomly chosen other instance while leaving the instance feature vector unchanged, or vice versa. $\mathrm{RGAT}(G, \mathbf{X}, \tilde{\mathbf{x}}_f)$ denotes the model with a swapped instance feature vector, while $\mathrm{RGAT}(\tilde{G}, \tilde{\mathbf{X}}, \mathbf{x}_f)$ denotes the model with a swapped input graph.

Table~\ref{tab:ablation_best_gnn} summarizes the results of the ablation study.

\begin{table}[!htbp]
  \centering
  \setlength{\tabcolsep}{\tabablsep}
  \caption{Ablation of the best-performing GNN (RGAT, ENM loss, $\lvert A\rvert = 8$)}
  \label{tab:ablation_best_gnn}
  \begin{tabular}{lcccc}
    \toprule
    \tabablhead \\
    \midrule
    VBS                                            & 2.0806 & 100.0 & 100.0 & --      \\
    $\mathrm{RGAT}$              & 2.1248 & 52.4  & 20.0  & --      \\
    \midrule
    \multicolumn{5}{l}{Retrained without one input} \\
    \quad $\mathrm{RGAT}(G, \mathbf{X})$                    & 2.1262 & 51.6  & 17.6  & $-2.4$  \\
    \quad $\mathrm{MLP}(\mathbf{x}_f)$                      & 2.1263 & 51.3  & 17.3  & $-2.7$  \\
    \midrule
    \multicolumn{5}{l}{Inference-time swap} \\
    \quad $\mathrm{RGAT}(G, \mathbf{X}, \tilde{\mathbf{x}}_f)$       & 2.1336 & 47.3  & 4.2   & $-15.8$ \\
    \quad $\mathrm{RGAT}(\tilde{G}, \tilde{\mathbf{X}}, \mathbf{x}_f)$ & 2.1312 & 49.5  & 8.6   & $-11.5$ \\
    \midrule
    SBS                                            & 2.1359 & 44.3  & 0.0   & $-20.0$ \\
    \bottomrule
  \end{tabular}
\end{table}

When retraining the model with either branch omitted, we observe performances similar to the full GNN models presented in Table~\ref{tab:results_gnn}. Interestingly, the $\mathrm{RGAT}(G,\mathbf{X})$ model, which omits all RCPSP instance features, only loses 2.4\,pp of gap closed in comparison to the full RGAT.
The reverse also holds: The $\mathrm{MLP}(\mathbf{x}_f)$ using instance features only merely loses 2.7\,pp of gap closed. Similar to Section~\ref{sec:results}, we conduct a one-sided paired $t$-test, comparing the full RGAT model against the $\mathrm{MLP}(\mathbf{x}_f)$. The full model achieves a significantly lower mean $\phi$ ($p < 0.001$), with a mean difference of $-0.0015$. The additional graph-based representation therefore provides a significant, but small, benefit in terms of $\phi$.

To further investigate the role of the input graph, we study the behavior of the trained RGAT via the inference-time input swap outlined above. Contrary to what the previous results suggest, namely that the graph component has little impact on the algorithm selection, we find that the full RGAT model uses both the instance feature vector and the graph embedding simultaneously. Swapping the instance feature vector reduces the gap closed by 15.8\,pp from 20.0\,\% to 4.2\,\%. While less pronounced, swapping the input graph still has a considerable effect on performance, reducing the gap closed by 11.5\,pp to 8.6\,\%. Even though instance features are available in the full RGAT, the model still relies on the learned graph embedding $\mathbf{z}_G$ for its selection decisions.

This raises the question of what information is captured by $\mathbf{z}_G$, which we examine as follows. Using a k nearest neighbors (kNN) probe \citep{wu2018unsupervisedfeaturelearningnonparametric}, we determine an algorithm prediction for each test instance based on its k nearest neighbors in the graph embedding space: For a given test instance, we perform a forward pass of the trained RGAT and extract the latent representation $\mathbf{z}_G$.
Similarly, we determine the graph embedding for all training instances. We then determine the test instance's k nearest neighbors in the embedding space among the training instances. The predicted algorithm for the test instance is the one with the lowest $\phi$ averaged over these training set neighbors, for which the algorithm performances are known.

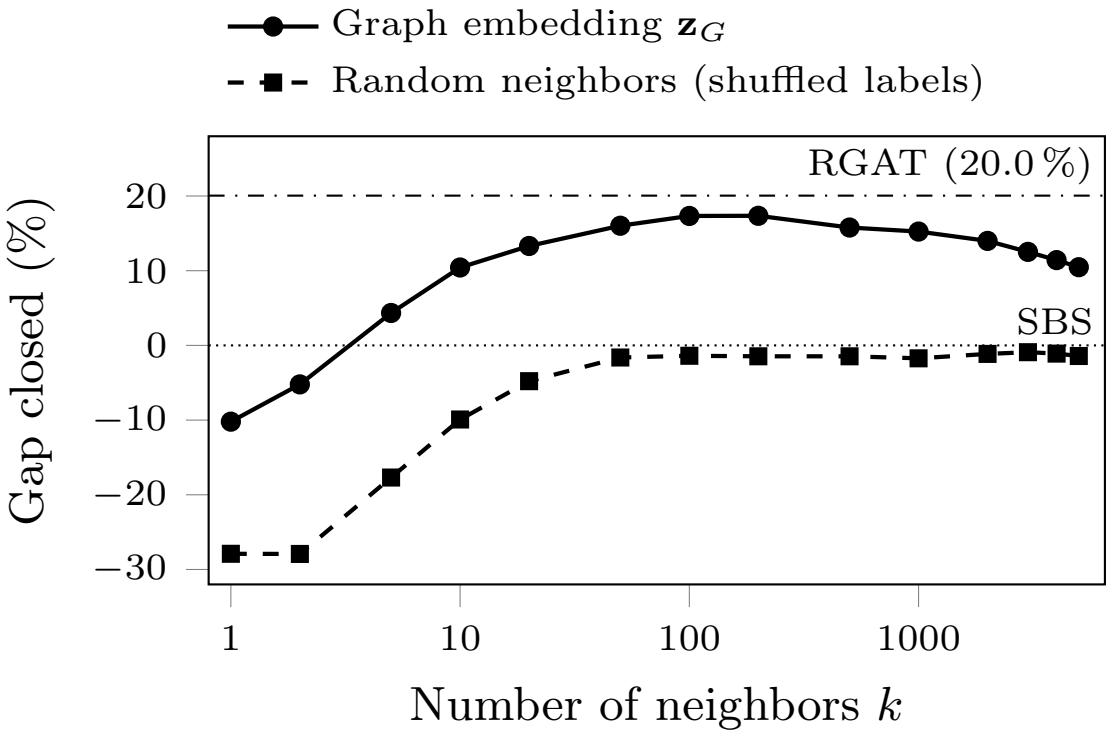
\begin{figure}[!htbp]
  \centering
  \begin{tikzpicture}
    \begin{axis}[
        xmode=log, log basis x=10,
        xmin=0.8, xmax=6500,
        ymin=-32, ymax=26,
        xtick={1,2,5,10,20,50,100,200,500,1000,2000,5000},
        xticklabels={1,2,5,10,20,50,100,200,500,1000,2000,5000},
        ytick={-30,-20,-10,0,10,20},
        xlabel={Number of neighbors $k$},
        ylabel={Gap closed (\%)},
        tick label style={font=\small},
        label style={font=\small},
        legend style={font=\small, at={(0.98,0.03)}, anchor=south east,
                      draw=black, fill=white, cells={anchor=west}},
        legend cell align=left,
        axis lines*=box,
        tick align=outside, xtick pos=bottom, ytick pos=left, xminorticks=false,
        clip=false,
        knnfig,
      ]

      \draw[black, thin, densely dotted] (axis cs:0.8,0) -- (axis cs:6500,0)
        node[pos=1, anchor=south east, font=\footnotesize, inner sep=2pt] {SBS};
      \draw[black, thin, dashdotted] (axis cs:0.8,20.05) -- (axis cs:6500,20.05)
        node[pos=1, anchor=south east, font=\footnotesize, inner sep=2pt] {RGAT (20.0\,\%)};

      \addplot[black, solid, thick, mark=*, mark size=1.5pt] coordinates {
        (1,-10.21) (2,-5.22) (5,4.34) (10,10.43) (20,13.31) (50,16.02) (100,17.33)
        (200,17.35) (500,15.78) (1000,15.24) (2000,13.99) (3000,12.52) (4000,11.42) (5000,10.47)
      };
      \addlegendentry{Graph embedding $\mathbf{z}_G$}

      \addplot[black, dashed, thick, mark=square*, mark size=1.3pt, mark options={solid}] coordinates {
        (1,-27.90) (2,-27.92) (5,-17.69) (10,-9.92) (20,-4.79) (50,-1.62) (100,-1.39)
        (200,-1.46) (500,-1.46) (1000,-1.73) (2000,-1.14) (3000,-0.91) (4000,-1.10) (5000,-1.42)
      };
      \addlegendentry{Random neighbors (shuffled labels)}
    \end{axis}
  \end{tikzpicture}
  \caption{kNN probe on the graph embedding $\mathbf{z}_G$ of the trained RGAT (ENM loss, $\lvert A\rvert = 8$)}
  \label{fig:knn_probe}
\end{figure}

Figure~\ref{fig:knn_probe} shows that much of the RGAT's total performance can be recovered using the model's intermediate graph representation $\mathbf{z}_G$ only. When choosing a neighborhood size of $k=100$ to $200$, the outlined kNN approach achieves a similar performance ($17.3\,\%$ gap closed) to other benchmark models. The GNN branch of the RGAT thus manages to embed graphs of instances that benefit from the same algorithms in close proximity in the graph embedding space. In this sense, $\mathbf{z}_G$ acts as a learned descriptor of the instance, derived directly from the project graph without the need for explicitly computed instance features. Figure~\ref{fig:knn_probe} also shows the dependence of this kNN approach on an adequate choice of neighborhood size: As k increases beyond 200, the gap closed diminishes and the overall performance gradually approaches that of the SBS. For reference, Figure~\ref{fig:knn_probe} also includes the data of selecting k random neighbors.

\section{Conclusion}
\label{sec:conclusion}

In this paper, we studied the ASP for the RCPSP using a GNN-based approach. While the algorithm selection models of prior works \citep{MESSELIS2014511, GUO2021114116, Data_Driven_Meta_Learning_CHU2023106290} relied solely on established RCPSP instance features and thus on tabular inputs, we investigated whether a selection model can benefit from additionally using the precedence graph of an RCPSP instance as input.

All studied prediction models, both GNNs and the tabular baseline models, outperformed the SBS approach in terms of the average normalized makespan $\phi$. While our best-performing GNN, an RGAT paired with the ENM loss function and $|A|=8$, significantly ($p=0.007$) outperformed the best baseline model, the effect size was vanishingly small.
Interestingly, we found that the use of the cost-sensitive ENM loss function did not significantly improve the performance of the prediction model in comparison to the BCE loss ($p=0.46$).

Even in the simple setting of only two priority rules in the algorithm portfolio, the studied models closed at most $33.1\,\%$ of the gap to the hypothetical VBS. As such, much of the improvement potential offered by algorithm selection remained unused in our study.

In our stratified investigation of the RGAT model's predictions, we found that much of the model's performance advantage over the SBS can be attributed to a few distinct instance subsets. Selecting the best-performing rule per benchmark set alone already closed $18.0\,\%$ of the gap, compared to $20.0\,\%$ for our best model, suggesting that the models largely learned to recognize the benchmark set an instance originates from.

To better understand the role of the input graph and the associated graph embedding $\mathbf{z}_G$, we performed an ablation study and found that the input graph carried relevant information for the decision model. We confirmed this with a kNN probe, which revealed that the trained GNN branch of our model embedded instances that benefit from the same algorithm in close proximity in the graph embedding space.

This led us to the conclusion that, while our studied GNNs improved only marginally upon existing tabular models, our work still paves the way for further research. Here, we propose two directions. In our work, we focused on the precedence graph, extended by resource nodes in the case of RGAT-H. However, the graph representation of an RCPSP instance is not limited to the AoN representation. \citet{gasse2019exactcombinatorialoptimizationgraph} represent mixed-integer linear programs as bipartite variable–constraint graphs. \citet{feng2019hypergraphneuralnetworks} introduce the concept of hypergraph neural networks. In the context of the RCPSP, these could be used to better model the potential resource conflicts of an instance by including minimal forbidden sets as hyperedges.

To study further prediction models, we also suggest curating a dataset specifically designed for the ASP. Given our set of considered algorithms and problem instances, the improvement potential, and therefore the learning signal, was small. In particular, the presence of a priority rule that performs well on the majority of instances and incurs only a small penalty on the remaining ones leaves the prediction model little incentive to deviate from the SBS. A dataset in which the algorithms exhibit stronger performance complementarity would therefore provide a more informative testbed for future selection models. Whether such a curated setting, both with respect to a preselection of instances and the inclusion of otherwise inferior algorithms, reflects the conditions under which algorithm selection would be applied in practice, however, remains an open question for future research.

\backmatter

\section*{Statements and Declarations}

\bmhead{Funding}
The authors did not receive support from any organization for the submitted work.

\bmhead{Competing interests}
The authors have no relevant financial or non-financial interests to disclose.

\bmhead{Data availability}
The benchmark instances used in this study are publicly available from their original sources (see Table~\ref{tab:instances}). The priority rule results and the code to reproduce the experiments are available from the corresponding author upon request.

\bmhead{Author contributions}
\textbf{Hendrik Weber:} Conceptualization, Data curation, Formal analysis, Investigation, Methodology, Software, Validation, Visualization, Writing -- original draft, Writing -- review \& editing.
\textbf{Rainer Kolisch:} Conceptualization, Methodology, Supervision, Writing -- review \& editing.

\clearpage
\edef\mainfigurecount{\number\value{figure}}
\begin{appendices}
\setcounter{figure}{\mainfigurecount}
\renewcommand{\thefigure}{\arabic{figure}}
\counterwithin*{table}{section}  %
\section{Metrics for improvement potential}
\label{app:proof_competitiveness}

We adapt the metrics of competitiveness ratio ($\mathrm{CR}$), equipotency ($\mathrm{EQ}$), reach ($\mathrm{RE}$), and potential impact ($\mathrm{PI}$) introduced by \citet{MESSELIS2014511} to the general setting of $|A| \geq 2$ as follows:

Given a set of problem instances $P$ and two algorithms $a_i, a_j \in A = \{a_1, \ldots, a_{|A|}\}$, we denote the set of instances on which $a_i$ achieves a strictly lower makespan than $a_j$ as
\begin{equation*}
    P_{a_i \succ a_j} = \{p \in P : C_{\max}(p, a_i) < C_{\max}(p, a_j)\}
\end{equation*}

We let $W(a)$ denote the set of instances on which algorithm $a$ achieves the lowest makespan within the algorithm portfolio, including ties:
\begin{equation*}
    W(a) = \{p \in P : C_{\max}(p, a) = \min_{\alpha \in A} C_{\max}(p, \alpha)\}.
\end{equation*}
$|W(a)|$ therefore gives the number of non-unique ``wins'' of algorithm $a$ on $P$.
Following the logic of the two-algorithm case, we rely on the idea of a single best-performing algorithm in comparison to the remaining candidate algorithms. In this context, we define the best-performing algorithm as the algorithm with the most wins, $\mathrm{SBS}_{maj} = \arg\max_{a \in A} |W(a)|$, and note that $\mathrm{SBS}_{maj}$ does not necessarily coincide with the algorithm that exhibits the lowest average normalized makespan on the considered dataset (cf.\ SBS below).

We let the VBS denote a hypothetical model that always selects the best algorithm from a given set (cf.\ Section~\ref{subsec:algorithm_portfolios}). Additionally, for a subset $B \subseteq A$, we write $\mathrm{VBS}_B$, i.e., $C_{\max}(p, \mathrm{VBS}_B) = \min_{a \in B} C_{\max}(p, a)$, and simply $\mathrm{VBS}$ for $B = A$. To consider the remaining algorithms $A' = A \setminus \{\mathrm{SBS}_{maj}\}$, we compare $\mathrm{SBS}_{maj}$ to $\mathrm{VBS}_{A'}$. This represents the hypothetical best-case scenario of always choosing the algorithm associated with the lowest makespan on instances where $\mathrm{SBS}_{maj}$ fails to perform best.

The competitiveness ratio then describes the fraction of all instances that can be improved with an algorithm selection approach.

\begin{equation}
    \mathrm{CR} = \frac{|P_{\mathrm{VBS}_{A'} \succ \mathrm{SBS}_{maj}}|}{|P|}
\end{equation}

Similarly, the equipotency describes the fraction of instances that can be improved via algorithm selection on the subset of instances where $\mathrm{VBS}_{A'}$ and $\mathrm{SBS}_{maj}$ perform differently.

\begin{equation}
    \mathrm{EQ} = \frac{|P_{\mathrm{VBS}_{A'} \succ \mathrm{SBS}_{maj}}|}{|P_{\mathrm{VBS}_{A'} \succ \mathrm{SBS}_{maj}}|+|P_{\mathrm{SBS}_{maj} \succ \mathrm{VBS}_{A'}}|}
\end{equation}

The reach then gives the fraction of instances where $\mathrm{VBS}_{A'}$ and $\mathrm{SBS}_{maj}$ perform differently.

\begin{equation}
    \mathrm{RE} = \frac{|P_{\mathrm{SBS}_{maj} \succ \mathrm{VBS}_{A'}}| + |P_{\mathrm{VBS}_{A'} \succ \mathrm{SBS}_{maj}}|}{|P|}
\end{equation}

Note that we omit the scaling factor included in the definitions of \citet{MESSELIS2014511}, so that all three metrics can be interpreted directly as fractions of instances and so that $\mathrm{CR} = \mathrm{EQ} \cdot \mathrm{RE}$ holds. We note that $\mathrm{CR} \in [0, (|A|-1)/|A|]$, whereas $\mathrm{EQ} \in [0,1]$.

\begin{proposition}
    \label{prop:competitiveness_bound}
    For any algorithm portfolio $A$ with $|A| \geq 2$, it holds that
    \begin{equation*}
        \mathrm{CR}=\frac{|P_{\mathrm{VBS}_{A'} \succ \mathrm{SBS}_{maj}}|}{|P|} \leq \frac{|A|-1}{|A|}.
    \end{equation*}
\end{proposition}

\begin{proof}
    Every instance $p \in P$ is contained in $W(a)$ for at least one $a \in A$, hence $\sum_{a \in A} |W(a)| \geq |P|$. Since $|W(\mathrm{SBS}_{maj})| \geq |W(a)|$ for all $a \in A$ by definition of $\mathrm{SBS}_{maj}$, it follows that $|P| \leq \sum_{a \in A} |W(a)| \leq |A| \cdot |W(\mathrm{SBS}_{maj})|$, i.e., $|W(\mathrm{SBS}_{maj})| \geq |P|/|A|$. Moreover, $\mathrm{SBS}_{maj}$ achieves the lowest makespan on an instance if and only if $\mathrm{VBS}_{A'}$ does not strictly outperform it. The sets $W(\mathrm{SBS}_{maj})$ and $P_{\mathrm{VBS}_{A'} \succ \mathrm{SBS}_{maj}}$ therefore partition $P$, and $|W(\mathrm{SBS}_{maj})| = |P| - |P_{\mathrm{VBS}_{A'} \succ \mathrm{SBS}_{maj}}|$. Combining both results yields
    \begin{equation*}
        \begin{split}
        \frac{|P_{\mathrm{VBS}_{A'} \succ \mathrm{SBS}_{maj}}|}{|P|} &= 1 - \frac{|W(\mathrm{SBS}_{maj})|}{|P|} \iicolbreak
        \leq 1 - \frac{1}{|A|} = \frac{|A|-1}{|A|}. \qedhere
        \end{split}
    \end{equation*}
\end{proof}

As discussed by \citet{MESSELIS2014511}, the aforementioned metrics only consider the number of instances on which an algorithm performs best, without taking into account the differences in the achieved performances. For this reason, the authors introduce the potential impact, which describes the relative improvement that the VBS can achieve compared to using the single best algorithm. We let the SBS denote the priority rule with the lowest average normalized makespan on the considered dataset, $\mathrm{SBS} = \arg\min_{a \in A} \frac{1}{|P|} \sum_{p \in P} \phi_{p,a}$. We then define the potential impact as
\begin{equation}
    \mathrm{PI} = \frac{\sum_{p \in P} \phi_{p,\mathrm{SBS}} - \sum_{p \in P} \phi_{p,\mathrm{VBS}}}{\sum_{p \in P} \phi_{p,\mathrm{VBS}}}.
\end{equation}

\onecolumn
\section{Overview Table of Instance Features, Activity Features and Resource Features}

\newcolumntype{P}[1]{>{\raggedright\arraybackslash}p{#1}}

\subsection{Instance Features}
\label{app:instance_features}

{\small
\begin{longtable}{@{}l P{0.40\linewidth} P{0.45\linewidth}@{}}
\caption{Instance features}
\label{tab:instance_features}\\
\toprule
Abbr. & Name & Source \\
\midrule
\endfirsthead
\toprule
Abbr. & Name & Source \\
\midrule
\endhead
\bottomrule
\endfoot
$n$ & Number of non-dummy activities
  &  \\
$|K|$ & Number of renewable resources
  &  \\
CPM & Critical path length
  &  \citet{kelley1959critical}\\
CNC & Coefficient of network complexity
  & \citet{pascoe1966allocation} \\
OS & Order strength
  & \citet{mastor1970experimental} \\
SPI & Serial/parallel indicator ($I_2$)
  & \citet{tavares1999risk} \\
AD & Activity distribution ($I_3$)
  & \citet{VANHOUCKE2008adequacy} \\
LA & Short arcs indicator ($I_4$)
  & \citet{tavares1999risk} \\
$I_5$ & Long arcs indicator
  & \citet{VANHOUCKE2008adequacy} \\
TF & Topological float indicator ($I_6$)
  & \citet{VANHOUCKE2008adequacy} \\
RF & Resource factor
  & \citet{pascoe1966allocation} \\
RU & Resource use
  & \citet{demeulemeester2003rangen} \\
RS & Resource strength
  & \citet{Kolisch1995ProGen} \\
RC & Resource-constrainedness
  & \citet{patterson1976project} \\
$W_{\mathrm{prec}}$ & Width of the precedence graph
  & \citet{van2024summary} \\
DR & Disjunction ratio
  & \citet{baptiste2000constraint} \\
FFR & Free float ratio
  & \citet{AlvarezValdes1989} \\
\end{longtable}
}

\subsection{Activity Node Features}
\label{app:activity_features}

{\small
\begin{longtable}{@{}l P{0.40\linewidth} P{0.45\linewidth}@{}}
\caption{Activity node features for activity $i \in V$}
\label{tab:activity_features}\\
\toprule
Abbr. & Name & Source \\
\midrule
\endfirsthead
\toprule
Abbr. & Name & Source \\
\midrule
\endhead
\bottomrule
\endfoot
$p_i$ & Duration
  &  \\
$WC_i$ & Work content
  & \citet{davis_and_patterson_1975} \\
$ES_i$ & Earliest start
  & \citet{kelley1959critical} \\
$EF_i$ & Earliest finish
  & \citet{kelley1959critical} \\
$LS_i$ & Latest start
  & \citet{kelley1959critical} \\
$LF_i$ & Latest finish
  & \citet{kelley1959critical} \\
$TS_i$ & Total slack
  & \citet{kelley1959critical} \\
$FF_i$ & Free float
  & \citet{kelley1959critical} \\
$pl_i$ & Progressive level
  & \citet{elmaghraby1977activity} \\
$rl_i$ & Regressive level
  & \citet{elmaghraby1977activity} \\
$TF_i$ & Topological float
  & \citet{tavares1999risk} \\
$NP_i$ & Number of immediate predecessors
  &  \citet{Cooper_1976} \\
$NS_i$ & Number of immediate successors
  &  \citet{Cooper_1976} \\
$NTP_i$ & Number of transitive predecessors
  &  \citet{Cooper_1976} \\
$NTS_i$ & Number of transitive successors
  &  \citet{Cooper_1976} \\
$NRJ_i$ & Number of non-related jobs
  & \citet{Cooper_1976} \\
$RPW1_i$ & Rank positional weight (transitive)
  & \citet{Cooper_1976} \\
$RPW2_i$ & Rank positional weight
  & \citet{AlvarezValdes1989} \\
$POP_i$ & Product of priorities
  & \citet{Cooper_1976}\\
$RED_i$ & Resource-equivalent duration
  & \citet{pascoe1965experimental} \\
$CRED_i$ & Cumulative resource-equivalent duration
  & \citet{pascoe1965experimental} \\
$FPS_i$ & Float per successor
  & \citet{AlvarezValdes1989} \\
$SPL_i$ & Successors per level
  & \citet{AlvarezValdes1989} \\
$MaxR_i$ & Maximum resource requirement
  & \citet{MESSELIS2014511} \\
$AvgR_i$ & Average resource requirement
  &  \citet{MESSELIS2014511} \\
$VarR_i$ & Variance of resource requirement
  & \citet{MESSELIS2014511}\\
$CP_i$ & On critical path
  & \citet{kelley1959critical} \\
\end{longtable}
}

\subsection{Resource Node Features}
\label{app:resource_features}

{\small
\begin{longtable}{@{}l P{0.40\linewidth} P{0.45\linewidth}@{}}
\caption{Resource node features for resource $k \in K$}
\label{tab:resource_features}\\
\toprule
Abbr. & Name & Source \\
\midrule
\endfirsthead
\toprule
Abbr. & Name & Source \\
\midrule
\endhead
\bottomrule
\endfoot
$R_k$ & Resource availability
  &  \\
$RF_k$ & Resource factor
  & \citet{pascoe1966allocation}; \citet{Kolisch1995ProGen} \\
$RS_k$ & Resource strength
  & \citet{Kolisch1995ProGen} \\
$RC_k$ & Resource-constrainedness
  & \citet{patterson1976project} \\
$u_k$ & Number of requiring activities
  &  \\
\end{longtable}
}

\section{Learning Behavior}
\label{subsec:learning_behavior}

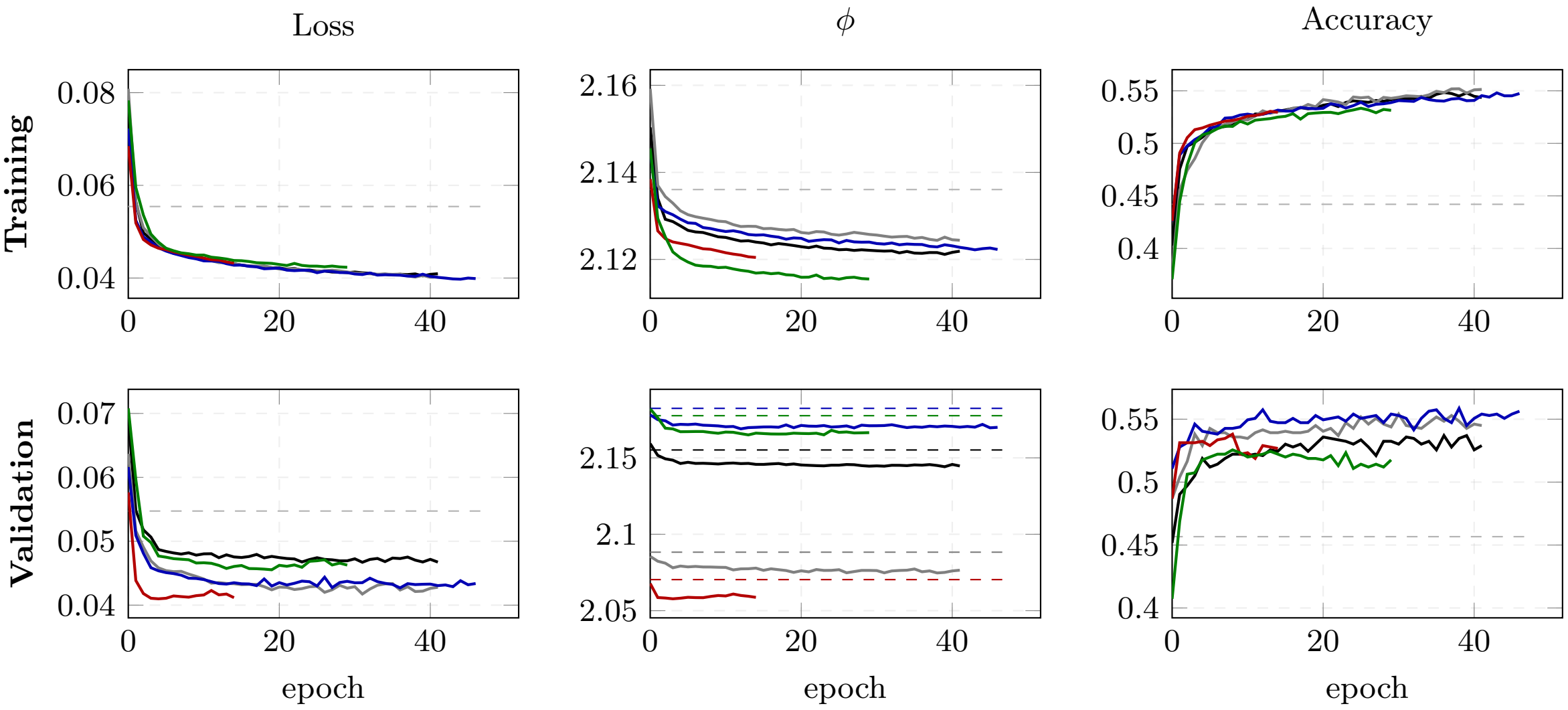
\begin{figure}[!htbp]
    \centering

    \begin{tikzpicture}

    \begin{groupplot}[
        group style={
            group size=3 by 2,
            horizontal sep=1.3cm,
            vertical sep=0.9cm,
        },
        width=0.34\textwidth,
        height=0.24\textwidth,
        grid=major,
        grid style={dashed, opacity=0.25},
        tick label style={font=\small},
        label style={font=\small},
        title style={font=\small},
        xmin=0,
        scaled y ticks=false,
        yticklabel style={
            /pgf/number format/fixed,
            /pgf/number format/precision=2,
        }
    ]

    \nextgroupplot[title={Loss}, ylabel={\textbf{Training}}]

    \addplot[
        gray!60,
        dashed,
        thin,
        forget plot,
    ] coordinates {
        (0,0.05543327863501113)
        (47,0.05543327863501113)
    };

    \addplot[black, thick, no marks]
        table[x=epoch,y=fold0_train_loss,col sep=comma]
        {plot_data_wide.csv};

    \addplot[gray, thick, no marks]
        table[x=epoch,y=fold1_train_loss,col sep=comma]
        {plot_data_wide.csv};

    \addplot[blue!70!black, thick, no marks]
        table[x=epoch,y=fold2_train_loss,col sep=comma]
        {plot_data_wide.csv};

    \addplot[red!70!black, thick, no marks]
        table[x=epoch,y=fold3_train_loss,col sep=comma]
        {plot_data_wide.csv};

    \addplot[green!50!black, thick, no marks]
        table[x=epoch,y=fold4_train_loss,col sep=comma]
        {plot_data_wide.csv};

    \nextgroupplot[title={$\phi$}]

            \addplot[
        gray!60,
        dashed,
        thin,
        forget plot,
    ] coordinates {
        (0,2.1360520710134656)
        (47,2.1360520710134656)
    };

    \addplot[black, thick, no marks]
        table[x=epoch,y=fold0_train_phi,col sep=comma]
        {plot_data_wide.csv};

    \addplot[gray, thick, no marks]
        table[x=epoch,y=fold1_train_phi,col sep=comma]
        {plot_data_wide.csv};

    \addplot[blue!70!black, thick, no marks]
        table[x=epoch,y=fold2_train_phi,col sep=comma]
        {plot_data_wide.csv};

    \addplot[red!70!black, thick, no marks]
        table[x=epoch,y=fold3_train_phi,col sep=comma]
        {plot_data_wide.csv};

    \addplot[green!50!black, thick, no marks]
        table[x=epoch,y=fold4_train_phi,col sep=comma]
        {plot_data_wide.csv};

    \nextgroupplot[title={Accuracy}]

    \addplot[
        gray!60,
        dashed,
        thin,
        forget plot,
    ] coordinates {
        (0,0.44199700973894185)
        (47,0.44199700973894185)
    };

    \addplot[black, thick, no marks]
        table[x=epoch,y=fold0_train_accuracy,col sep=comma]
        {plot_data_wide.csv};

    \addplot[gray, thick, no marks]
        table[x=epoch,y=fold1_train_accuracy,col sep=comma]
        {plot_data_wide.csv};

    \addplot[blue!70!black, thick, no marks]
        table[x=epoch,y=fold2_train_accuracy,col sep=comma]
        {plot_data_wide.csv};

    \addplot[red!70!black, thick, no marks]
        table[x=epoch,y=fold3_train_accuracy,col sep=comma]
        {plot_data_wide.csv};

    \addplot[green!50!black, thick, no marks]
        table[x=epoch,y=fold4_train_accuracy,col sep=comma]
        {plot_data_wide.csv};

    \nextgroupplot[ylabel={\textbf{Validation}}, xlabel={epoch}]

        \addplot[
        gray!60,
        dashed,
        thin,
        forget plot,
    ] coordinates {
        (0,0.05472550960015381)
        (47,0.05472550960015381)
    };

    \addplot[black, thick, no marks]
        table[x=epoch,y=fold0_val_loss,col sep=comma]
        {plot_data_wide.csv};

    \addplot[gray, thick, no marks]
        table[x=epoch,y=fold1_val_loss,col sep=comma]
        {plot_data_wide.csv};

    \addplot[blue!70!black, thick, no marks]
        table[x=epoch,y=fold2_val_loss,col sep=comma]
        {plot_data_wide.csv};

    \addplot[red!70!black, thick, no marks]
        table[x=epoch,y=fold3_val_loss,col sep=comma]
        {plot_data_wide.csv};

    \addplot[green!50!black, thick, no marks]
        table[x=epoch,y=fold4_val_loss,col sep=comma]
        {plot_data_wide.csv};

    \nextgroupplot[xlabel={epoch}]

\addplot[black, dashed, thin, forget plot] coordinates {(0,2.15515172190949) (47,2.15515172190949)};
\addplot[gray, dashed, thin, forget plot] coordinates {(0,2.0882773721343955) (47,2.0882773721343955)};
\addplot[blue!70!black, dashed, thin, forget plot] coordinates {(0,2.182375131993308) (47,2.182375131993308)};
\addplot[red!70!black, dashed, thin, forget plot] coordinates {(0,2.070328819305282) (47,2.070328819305282)};
\addplot[green!50!black, dashed, thin, forget plot] coordinates {(0,2.17757652767248) (47,2.17757652767248)};

    \addplot[black, thick, no marks]
        table[x=epoch,y=fold0_val_phi,col sep=comma]
        {plot_data_wide.csv};

    \addplot[gray, thick, no marks]
        table[x=epoch,y=fold1_val_phi,col sep=comma]
        {plot_data_wide.csv};

    \addplot[blue!70!black, thick, no marks]
        table[x=epoch,y=fold2_val_phi,col sep=comma]
        {plot_data_wide.csv};

    \addplot[red!70!black, thick, no marks]
        table[x=epoch,y=fold3_val_phi,col sep=comma]
        {plot_data_wide.csv};

    \addplot[green!50!black, thick, no marks]
        table[x=epoch,y=fold4_val_phi,col sep=comma]
        {plot_data_wide.csv};

    \nextgroupplot[xlabel={epoch}]

    \addplot[
        gray!60,
        dashed,
        thin,
        forget plot,
    ] coordinates {
        (0,0.4566552901023891)
        (47,0.4566552901023891)
    };

    \addplot[black, thick, no marks]
        table[x=epoch,y=fold0_val_accuracy,col sep=comma]
        {plot_data_wide.csv};

    \addplot[gray, thick, no marks]
        table[x=epoch,y=fold1_val_accuracy,col sep=comma]
        {plot_data_wide.csv};

    \addplot[blue!70!black, thick, no marks]
        table[x=epoch,y=fold2_val_accuracy,col sep=comma]
        {plot_data_wide.csv};

    \addplot[red!70!black, thick, no marks]
        table[x=epoch,y=fold3_val_accuracy,col sep=comma]
        {plot_data_wide.csv};

    \addplot[green!50!black, thick, no marks]
        table[x=epoch,y=fold4_val_accuracy,col sep=comma]
        {plot_data_wide.csv};

    \end{groupplot}

    \end{tikzpicture}

    \caption{
        Training and validation loss, $\phi$, and accuracy
        across the five cross-validation folds}
    \label{fig:training_validation_curves}

\end{figure}

Figure~\ref{fig:training_validation_curves} shows the training and validation curves of the best-performing GNN model (RGAT, $|A|=8$, ENM loss). Dashed horizontal lines indicate the loss, $\phi$ and accuracy of the SBS.

\end{appendices}

\bibliography{rcpsp_ml}

\end{document}